\documentclass[11pt]{amsart}
\usepackage[T1]{fontenc}
\usepackage{lmodern,microtype,amsmath,amssymb,amsthm,mathtools,mathrsfs}
\usepackage[margin=1.05in]{geometry}
\usepackage{tikz-cd,needspace}
\usepackage[hidelinks]{hyperref}
\usepackage{aliascnt}
\usepackage[nameinlink]{cleveref}
\newtheorem{theorem}{Theorem}[section]
\newaliascnt{proposition}{theorem}
\newtheorem{proposition}[proposition]{Proposition}
\aliascntresetthe{proposition}
\newaliascnt{lemma}{theorem}
\newtheorem{lemma}[lemma]{Lemma}
\aliascntresetthe{lemma}
\newaliascnt{corollary}{theorem}
\newtheorem{corollary}[corollary]{Corollary}
\aliascntresetthe{corollary}
\newaliascnt{hypothesis}{theorem}

\aliascntresetthe{hypothesis}
\crefname{proposition}{proposition}{propositions}
\Crefname{proposition}{Proposition}{Propositions}
\crefname{lemma}{lemma}{lemmas}
\Crefname{lemma}{Lemma}{Lemmas}
\crefname{corollary}{corollary}{corollaries}
\Crefname{corollary}{Corollary}{Corollaries}
\crefname{hypothesis}{hypothesis}{hypotheses}
\Crefname{hypothesis}{Hypothesis}{Hypotheses}
\theoremstyle{remark}
\newtheorem*{remark}{Remark}
\theoremstyle{plain}
\numberwithin{equation}{section}
\newcommand{\R}{\mathbb R}
\newcommand{\C}{\mathbb C}
\newcommand{\Orb}{\operatorname{Orb}}
\newcommand{\sgn}{\operatorname{sgn}}
\newcommand{\tr}{\operatorname{tr}}
\newcommand{\op}{\mathsf T}
\newcommand{\ddc}{dd^c}
\newcommand{\erfc}{\operatorname{erfc}}
\newcommand{\E}{\mathbb E}

\allowdisplaybreaks[1]
\title[Periods of diagonal Green currents and orbital integrals]{Periods of diagonal Green currents and derivatives of Jacquet--Rallis orbital integrals}
\author{Congling Qiu}
\date{Working manuscript, November 27, 2026}
\begin{document}
\begin{abstract}
We prove an identity between periods of Green currents for the diagonal of a complex two-ball and derivatives of Jacquet--Rallis orbital integrals, modulo orbital integrals on the unitary group. This gives an archimedean comparison in the relative trace formula approach to the arithmetic Gan--Gross--Prasad conjecture. The proof consists of two parts. We first compare the periods of a diagonal Green current and an incidence Green current in arbitrary dimension. In dimension two, the incidence locus is the intersection of two divisors, which is an analogue of W. Zhang's geometric reduction in his proof of the arithmetic fundamental lemma. Using this description of the incidence locus, we compute the incidence Green period and relate it to derivatives of orbital integrals of the Gaussian function of Mihatsch, Sankaran and Yang.
\end{abstract}
\maketitle
\setcounter{tocdepth}{1}\tableofcontents
\section{Introduction}\label{sec:intro}
The arithmetic Gan--Gross--Prasad conjecture \cite[\S27]{GGP} generalizes the Gross--Zagier formula to unitary Shimura varieties. To approach this conjecture, W. Zhang \cite{Zha12} proposed an arithmetic variant of the Jacquet--Rallis relative trace formula, which relates arithmetic intersection numbers to derivatives of relative trace distributions. In this paper, we establish an archimedean orbital integral comparison in this approach for $U(2)\times U(3)$.

\subsection{Main result}
Let $n\geq 2$. Let $W$ be a nondegenerate hermitian space over $\C$ of dimension $n$, and let $V=W\oplus W^\perp$ be the orthogonal direct sum of $W$ and a positive-definite hermitian line $W^\perp$. Put
\[
 \mathsf{H}=U(W),\qquad \mathsf{G}=U(W)\times U(V),\qquad \mathsf{G}'=\mathrm{GL}_{n}(\C)\times\mathrm{GL}_{n+1}(\C).
\]
Via the natural embedding $U(W)\hookrightarrow U(V)$ acting trivially on $W^\perp$, we embed $\mathsf{H}$ diagonally into $\mathsf{G}$. On the linear side, put
\[
 \mathsf{H}_{\C}=\mathrm{GL}_{n}(\C),\qquad \mathsf{H}_{\R}=\mathrm{GL}_{n}(\R)\times\mathrm{GL}_{n+1}(\R),
\]
where $\mathsf{H}_{\C}$ is embedded diagonally into $\mathsf{G}'$ via the standard embedding of $\mathrm{GL}_{n}$ into $\mathrm{GL}_{n+1}$. We write $\iota$ for the inclusion $U(W)\hookrightarrow U(V)$ and for the standard inclusions $\mathrm{GL}_{n}\hookrightarrow\mathrm{GL}_{n+1}$ over $\R$ and $\C$.

For $\delta=(g_1,g_2)\in\mathsf{G}$ and $\gamma=(a_1,a_2)\in\mathsf{G}'$, put
\[
 g=\iota(g_1)^{-1}g_2,\qquad a=\iota(a_1)^{-1}a_2,\qquad S=a\bar a^{-1}.
\]
Regular semisimplicity is understood in the relative sense throughout the paper; see \Cref{subsec:relative}. We say that regular semisimple elements $\delta$ and $\gamma$ match if $g$ and $S$ are conjugate under $\mathrm{GL}_{n}(\C)$, embedded into $\mathrm{GL}_{n+1}(\C)$.

Throughout the paper, we use Schwartz spaces of Nash manifolds \cite{AGNash}, not Harish-Chandra Schwartz spaces. For Schwartz functions $f$ on $\mathsf{G}$ and $f'$ on $\mathsf{G}'$, define the orbital integrals
\[
 O_U(\delta,f)=\int_{\mathsf{H}\times \mathsf{H}}f(h_1^{-1}\delta h_2)\,dh_1\,dh_2
\]
and
\[
 O_{\Omega_{\mathrm{tr}}}(s,\gamma,f')=\Omega_{\mathrm{tr}}(\gamma)\int_{\mathsf{H}_{\C}\times \mathsf{H}_{\R}}f'(h_1^{-1}\gamma h_2)\eta(h_2)|\det h_1|_{\C}^{s}\,dh_1\,dh_2,
\]
where $\eta(h_2)=\sgn(\det r)^{n+1}\sgn(\det r')^{n}$ for $h_2=(r,r')\in\mathsf{H}_{\R}$, $|c|_{\C}=c\bar c$, and $\Omega_{\mathrm{tr}}$ is the Jacquet--Rallis transfer factor with the convention of \Cref{subsec:relative}. We normalize the Haar measures later. The unitary forms are obtained by letting $W$ vary over the isometry classes of nondegenerate hermitian spaces of dimension $n$, with $W^\perp$ positive definite as above. We say that $f'$ transfers to a collection of functions on the unitary forms if their orbital integrals agree with $O_{\Omega_{\mathrm{tr}}}(0,\gamma,f')$ on matching regular semisimple elements.

Now suppose that $W$ and $V$ have signatures $(n-1,1)$ and $(n,1)$, respectively. Let $\mathbb B(W)$ and $\mathbb B(V)$ be the corresponding hermitian symmetric domains of negative lines. Put $D=\mathbb B(W)$ and $D_{n}=\mathbb B(V)$, and let $\Delta_{n}$ be the diagonal in $D_{n}\times D_{n}$. We call an $(n-1,n-1)$-current $G$ on $D_{n}\times D_{n}$ an \emph{invariant Schwartz Green current} for $\Delta_n$ if it satisfies the following conditions:
\begin{enumerate}
\item $G$ is invariant under the diagonal action of $U(V)$ and smooth off $\Delta_{n}$.
\item $\ddc G+[\Delta_{n}]$ is smooth, with $\ddc=\frac{i}{2\pi}\partial\bar\partial$.
\item For every pair of nonnegative integers $m,N$,
\[
 \|\nabla^m G(x,y)\|\le C_{m,N}e^{-Nd(x,y)}\qquad(d(x,y)\ge1),
\]
where $d$ is the hyperbolic distance on $D_{n}$ normalized to have holomorphic sectional curvature $-4$, and the norms and covariant derivatives are taken with respect to the product invariant hermitian metric.
\end{enumerate}
We refer to condition (3) as \emph{Schwartz decay}. Such Green currents exist; see, for example, \Cref{subsec:diaggreen}. For $g\in U(V)$, consider the map
\[
 i_g:D\longrightarrow D_{n}\times D_{n},\qquad \ell\longmapsto(\ell,g\ell).
\]
For an invariant Schwartz Green current $G$ and regular semisimple $\delta=(g_1,g_2)$, define the Green period
\[
 H(\delta,G)=H(\iota(g_1)^{-1}g_2,G),
\]
where
\[
 H(g,G)=\int_D i_g^*G.
\]
The integral converges absolutely by \Cref{lem:displacement}. Our main result is the following.
\begin{theorem}\label{thm:main}
Assume $n=2$. There exists a Schwartz function $f'^0$ on $\mathsf{G}'$ with the following properties:
\begin{enumerate}
\item $f'^0$ transfers to the constant function $1$ on the compact unitary form and to zero on all other unitary forms.
\item For every invariant Schwartz Green current $G$, there exists a Schwartz function $f_{\mathrm{corr}}$ on $\mathsf{G}$ such that, for every matching regular semisimple pair $(\gamma,\delta)$ with $\delta\in\mathsf{G}$,
\[
 H(\delta,G)-O'_{\Omega_{\mathrm{tr}}}(0,\gamma,f'^0)=O_U(\delta,f_{\mathrm{corr}}),
\]
where the prime denotes differentiation with respect to $s$ at zero.
\end{enumerate}
\end{theorem}
The construction of $f'^0$ is based on the Gaussian function of Mihatsch, Sankaran and Yang, whose transfer in the Lie algebra setting is determined in \cite{MSY}. Note that $f'^0$ is independent of the choice of the Green current $G$.

\subsection{Strategy of the proof}
We outline the proof. We use the exponential map to pass to the Lie algebra setting. The two main ingredients of the proof are:
\begin{itemize}
\item \textbf{Geometric comparison.} The inverse image of the diagonal under $i_g$ is the locus of lines in $D$ fixed by $g$, which we call the \emph{incidence locus}. It is the zero locus of a natural section of a vector bundle. This suggests replacing the diagonal Green current by the Green current associated with the corresponding section in the Lie algebra setting, which we call the incidence Green current.

The key step is to complexify the matrix parameter and compare the resulting families of Green currents using an equivariant version of the regularization theorem of Gillet and Soul\'e. We show that both a change of the diagonal Green current and its replacement by the incidence Green current change the period only by an orbital integral on the unitary side. A similar principle already appeared in \cite[(3.28)]{Qiu}. This comparison works in arbitrary dimension.

\item \textbf{Analytic comparison.} When $n=2$, the decomposition $V=W\oplus W^\perp$ expresses the incidence locus in the Lie algebra setting as the intersection of two divisors. This is analogous to Zhang's geometric reduction in his proof of the arithmetic fundamental lemma \cite[\S4.2]{Zha21}. Using this description, we express the incidence Green period as the period of a star product of two Green functions of Kudla type. On the linear side, using the Mathai--Quillen description of the Gaussian function of Mihatsch, Sankaran and Yang \cite{MSY} and Stokes' formula, we obtain an integral expression for the derivative of its orbital integral. We then identify the two expressions by elementary analytic arguments.
\end{itemize}

We now define the incidence Green period $P$ and state the geometric comparison in arbitrary dimension.
Let $\mathcal L$ be the tautological line bundle on $D$. For a self-adjoint endomorphism $M$ of $V$, let $s_M$ be the section of $\operatorname{Hom}(\mathcal L,V/\mathcal L)$ given by
\[
 s_M(\ell):\ell\longrightarrow V/\ell,\qquad v\longmapsto Mv\bmod\ell.
\]
For regular semisimple $M$, let $P(M)$ be the integral over $D$ of the Green current associated with the section $2s_M$, defined using the superconnection construction (see \Cref{subsec:superconnection,subsec:incidence-period}). We call $P(M)$ the incidence Green period.

Let $\operatorname{inv}$ denote the map to the space of Jacquet--Rallis invariants in the Lie algebra setting (see \Cref{subsec:matrix}).
\begin{theorem}\label{thm:geometric-intro}
For every invariant Schwartz Green current $G$, there exist a neighborhood $\mathcal U$ of $\operatorname{inv}(0)$ in the space of invariants and a Schwartz function $f_0$ on the real vector space of self-adjoint endomorphisms of $V$ such that
\[
 H(e^{-iM},G)-P(M)=\int_{\mathsf{H}}f_0(h^{-1}Mh)\,dh
\]
for every regular semisimple self-adjoint $M$ with $\operatorname{inv}(M)\in\mathcal U$.
\end{theorem}
We prove a stronger version of this theorem in \Cref{sec:geometry}.

In \Cref{sec:prelim}, we prepare the background for the proof. The geometric and analytic comparisons are carried out in \Cref{sec:geometry,sec:analytic}, respectively. In \Cref{sec:normalization}, we determine the normalization of the Gaussian function and pass back to the group setting. Finally, in \Cref{sec:patching}, we prove \Cref{thm:main} using a partition of unity on the space of invariants.

\subsection{Global applications}
In applying \Cref{thm:main} to the arithmetic relative trace formula, there are two archimedean correction terms: the orbital integral of $f_{\mathrm{corr}}$ and the contribution arising from the difference between the admissible Green current and the automorphic sum of an invariant Schwartz Green current. Both correction terms vanish on the relevant automorphic components. Indeed, the archimedean components of the relevant representations belong to the Vogan $L$-packet of the trivial representation of the compact unitary pair $U(n)\times U(n+1)$. Since the trivial representation is distinguished, the local Gan--Gross--Prasad theorem of Beuzart-Plessis \cite[Theorem~12.4.1]{BP} implies that the members of this packet on $U(n-1,1)\times U(n,1)$ are not distinguished.

The vanishing of the second correction term also follows directly by considering weights. More precisely, the smooth form representing the difference of the two Green currents has degree $2n-2$, whereas the relevant discrete series representations occur only in differential forms of degree $2n-1$ (see \cite[Proof of Theorem~3.2]{Vogan}). Thus the corresponding components of the smooth form itself vanish. Both vanishing arguments work in arbitrary dimension and appeared in the higher-weight setting in \cite[Proof of Theorem~3.5.1]{Qiu}.

\subsection{Acknowledgements}
The author thanks Mathematical Reviews for inviting him to review the paper of Kings and Sprang \cite{KS}, which inspired the equivariant approach to the geometric comparison. The author acknowledges extensive assistance from ChatGPT, which supplied much of the technical detail throughout the paper. In particular, the method and explicit analytic computations in \Crefrange{subsec:radial-green}{subsec:comparison} are largely due to ChatGPT, with the arguments reorganized by the author. ChatGPT has also proposed a proof of the analytic comparison in arbitrary rank using a different method. The proposed proof is available \href{https://drive.google.com/file/d/1cZRE0LOtZf6KLDhHdY2xMCsieDwnu2wQ/view?usp=sharing}{here} and has not been independently verified by the author. Meanwhile, Yu Luo has informed the author that he has also obtained an archimedean comparison in arbitrary rank. The author also acknowledges assistance from Claude in reviewing and revising the manuscript.

\section{Preliminaries}\label{sec:prelim}
In this section, we introduce the orbital integrals and describe the relative orbits on the linear and unitary sides. We then pass to the Lie algebra setting using exponential maps. We recall the superconnection construction of Green currents and apply it to the diagonal, studying the convergence of the resulting periods.

\subsection{Relative orbits and orbital integrals}\label{subsec:relative}
For a complex-linear map between hermitian spaces, denote its hermitian adjoint by ${}^*$. We write $\op$ for the ordinary matrix transpose.

As in \cite[\S3.1]{Zha12}, the action of $\mathsf{H}\times \mathsf{H}$ on $\mathsf{G}$ by left and right translation reduces to the conjugation action of $\mathsf{H}$ on $U(V)$. Similarly, the action of $\mathsf{H}_{\C}\times \mathsf{H}_{\R}$ on $\mathsf{G}'$ reduces to the conjugation action of $\mathrm{GL}_{n}(\R)$ on the symmetric space
\[
 S_{n+1}=\{S\in\mathrm{GL}_{n+1}(\C):S\overline S=1\}.
\]
After complexification, both actions become the conjugation action of $\mathrm{GL}_{n}(\C)$ on $\mathrm{GL}_{n+1}(\C)$.

We now describe the invariants under these conjugation actions. Fix a unit vector $e\in W^\perp$ and let $e^\vee\in V^\vee$ be the covector vanishing on $W$ and taking value $1$ on $e$. On the linear side, let $e$ and $e^\vee$ be the standard coordinate vector $(0,\ldots,0,1)^\op$ and covector $(0,\ldots,0,1)$, respectively.

Let $\mathscr A_{\C}$ be the space of tuples $(p,m_1,\ldots,m_{n})$, where $p$ is a monic polynomial of degree $n+1$ with nonzero constant term and $m_j\in\C$. The invariant map for the complexified conjugation action is
\[
 \begin{aligned}
 \operatorname{inv}:\mathrm{GL}_{n+1}(\C)&\longrightarrow\mathscr A_{\C},\\
 Z&\longmapsto(p_Z,e^\vee Ze,\ldots,e^\vee Z^{n}e),
 \end{aligned}
\]
where $p_Z$ is the characteristic polynomial of $Z$. We use the same notation for its restrictions to $S_{n+1}$ and $U(V)$ and for the invariant maps on $\mathsf{G}'$ and $\mathsf{G}$ obtained by reduction to these spaces.

An element $Z$ is regular semisimple if and only if both families
\[
 (e,Ze,\ldots,Z^{n}e),\qquad (e^\vee,e^\vee Z,\ldots,e^\vee Z^{n})
\]
are linearly independent. We call $\delta\in\mathsf G$ (resp. $\gamma\in\mathsf G'$) regular semisimple if the corresponding element $g$ (resp. $S$) is regular semisimple. In particular, $e$ is a cyclic vector for $Z$, meaning that $\C[Z]e=V$ on the unitary side. Two regular semisimple elements on the linear and unitary sides match if and only if their invariants coincide (cf. \cite[\S2.1]{Zha12}).

On the real algebraic groups here, Schwartz functions have rapid decrease of all derivatives in algebraic group heights. For a Schwartz function $\bar f$ on $U(V)$, put
\[
 \Orb_{\mathsf{H}}(g,\bar f)=\int_{\mathsf{H}} \bar f(h^{-1}gh)\,dh.
\]
For regular semisimple elements, the relative orbital integrals on both sides converge absolutely \cite[Lemma~5.14 and \S7.1]{Lu}.

On the linear side, we use the transfer convention of \cite[\S2.4]{Zhang}. Fix a unitary character $\eta'_\infty$ of $\C^\times$ extending the sign character of $\R^\times$, and use the corresponding transfer factor $\Omega_{\mathrm{tr}}$ throughout. For $a\in \mathsf{H}_{\C}$ and $b\in \mathsf{H}_{\R}$, a change of variables gives
\[
 O_{\Omega_{\mathrm{tr}}}(s,a^{-1}\gamma b,f')
 =|\det a|_{\C}^{-s}O_{\Omega_{\mathrm{tr}}}(s,\gamma,f').
\]
In particular, if the orbital integral at $s=0$ vanishes, its derivative at zero depends only on the relative orbit of $\gamma$.

We equip all compact unitary groups with Haar measures of volume one.

For $W$ of signature $(n-1,1)$, fix a base point $o\in D$ and denote its stabilizer in $\mathsf H$ by $K_{\mathsf H}$. Normalize the Haar measure on $\mathsf H$ so that, with $\operatorname{vol}(K_{\mathsf H})=1$, the quotient measure on $\mathsf H/K_{\mathsf H}\simeq D$ is
\[
 \omega=\frac{\bigwedge_{j=1}^{n-1}(\frac{i}{2}d\zeta_j\wedge d\bar\zeta_j)}{(1-\|\zeta\|^2)^{n}},
\]
where $\zeta$ is the unit ball coordinate with $o$ at the origin. Use the same measure on both copies of $\mathsf H$ in $O_U$.

To relate periods on $D$ to conjugation orbital integrals, we use quotient integration. Let $x$ range over an $\mathsf H$-conjugation-invariant subset of $U(V)$ or its Lie algebra, and let $\mathcal F_x$ be a family of $(n-1,n-1)$-forms on $D$ satisfying
\[
 \mathcal F_{h^{-1}xh}=h^*\mathcal F_x\qquad(h\in\mathsf H).
\]
Define $\bar f_{\mathcal F}$ by $\mathcal F_x|_o=\bar f_{\mathcal F}(x)\omega|_o$. Quotient integration gives
\begin{equation}\label{eq:unfolding}
 \int_D\mathcal F_x=\int_{\mathsf{H}}\bar f_{\mathcal F}(h^{-1}xh)\,dh
\end{equation}
whenever the integrals converge absolutely. In the applications in \Cref{subsec:geometry-orbital,subsec:geometry-independence}, such families arise from the restriction of invariant differential forms to fibres or graphs and depend smoothly on both the parameter $x$ and the point of $D$.

To realize conjugation orbital integrals on $U(V)$ as relative orbital integrals on $\mathsf G$, for $\bar f\in\mathcal S(U(V))$ choose $a_{\mathsf{H}}\in C_c^\infty(\mathsf{H})$ of integral one and put
\[
 f(g_1,g_2)=a_{\mathsf{H}}(g_1)\bar f(\iota(g_1)^{-1}g_2).
\]
Then $f\in\mathcal S(\mathsf{G})$ and
\begin{equation}\label{eq:unitary-reduction}
 O_U(\delta,f)=\Orb_{\mathsf{H}}(g,\bar f),\qquad g=\iota(g_1)^{-1}g_2.
\end{equation}
Indeed, at $(1,g)$ change the left integration variable to $h_1=h_2 u$ and integrate $a_{\mathsf{H}}(u^{-1})$ first. The identity at general $\delta$ follows by relative invariance.

\subsection{Passage to the Lie algebra setting}\label{subsec:matrix}
As in \cite[\S3.1]{Zhang} and \cite[\S5]{MSY}, we pass from the group setting to the Lie algebra setting. Instead of the Cayley transform, we use exponential coordinates, which are more convenient for our archimedean calculations.

By multiplication by $i$, we identify the tangent space of $S_{n+1}$ at the identity with $\operatorname{Mat}_{n+1}(\R)$ and the Lie algebra of $U(V)$ with the space of self-adjoint endomorphisms of $V$. After complexification, both conjugation actions become the conjugation action of $\mathrm{GL}_{n}(\C)$ on $\operatorname{Mat}_{n+1}(\C)$. On the unitary side, we use the matrix realization of $\operatorname{End}_{\C}(V)$ with respect to a basis of $W$ followed by $e$.

Let $\mathscr A^{\mathrm{Lie}}_{\C}$ be the space of tuples $(p,m_1,\ldots,m_{n})$, where $p$ is an arbitrary monic polynomial of degree $n+1$ and $m_j\in\C$. The same formula defines the invariant map
\[
 \operatorname{inv}:\operatorname{Mat}_{n+1}(\C)\longrightarrow\mathscr A^{\mathrm{Lie}}_{\C}.
\]
We use the same definitions of regular semisimplicity and matching as in \Cref{subsec:relative}.

For later use in constructing exponential coordinates, computing transfer factors and proving the Schwartz estimates in \Cref{sec:geometry,sec:normalization}, we record some properties of holomorphic functional calculus.

For a square matrix $X$, denote its spectrum by $\sigma(X)$. For an open subset $U\subset\C$, put
\[
 \mathcal X_U=\{X\in\operatorname{Mat}_{n+1}(\C):\sigma(X)\subset U\}.
\]
A holomorphic function $h:U\to\C$ defines a matrix map
\[
 \begin{aligned}
 h_{\mathrm{mat}}:\mathcal X_U&\longrightarrow\operatorname{Mat}_{n+1}(\C),\\
 X&\longmapsto\frac{1}{2\pi i}\int_\Gamma h(z)(zI-X)^{-1}\,dz,
 \end{aligned}
\]
where $\Gamma$ is the union of positively oriented boundaries of disjoint small discs in $U$ around the distinct eigenvalues of $X$. Put $\mathscr A_U=\operatorname{inv}(\mathcal X_U)$. This is the open subset of $\mathscr A_{\C}^{\mathrm{Lie}}$ consisting of tuples $(p,m_1,\ldots,m_{n})$ for which all roots of $p$ lie in $U$. Indeed, choose a basis $(e,v_1,\ldots,v_{n})$ with $e^\vee v_j=m_j$ and take the companion matrix of $p$ in this basis, sending $e$ to $v_1$ and $v_j$ to $v_{j+1}$ for $j<n$.

\begin{proposition}\label{prop:fc}
Let $h:U\to\C$ be holomorphic.
\begin{enumerate}
\item[(i)] For $X\in\mathcal X_U$, we have
\[
 h_{\mathrm{mat}}(X)=\sum_{j=0}^{n} a_j^h(p_X)X^j,
\]
where the coefficients $a_j^h$ are holomorphic functions of the coefficients of $p_X$. The map $h_{\mathrm{mat}}$ is holomorphic and $\mathrm{GL}_{n+1}(\C)$-equivariant. Moreover,
\[
 h_{\mathrm{mat}}(X)^\dagger=(h^\dagger)_{\mathrm{mat}}(X^\dagger),
\]
where $\dagger$ denotes entrywise complex conjugation or hermitian adjunction, and $h^\dagger(z)=\overline{h(\bar z)}$ for $z\in\overline U$.
\item[(ii)] There is a unique holomorphic map $\widehat h:\mathscr A_U\longrightarrow\mathscr A_{\C}^{\mathrm{Lie}}$ such that
\[
 \operatorname{inv}\circ h_{\mathrm{mat}}=\widehat h\circ\operatorname{inv}.
\]
\item[(iii)] Put
\[
 \mathscr D(X)=\det\begin{pmatrix}e^\vee\\ e^\vee X\\ \vdots\\ e^\vee X^{n}\end{pmatrix}.
\]
Then
\[
 \begin{aligned}
 \mathscr D(h_{\mathrm{mat}}(X))&=J_h(p_X)\mathscr D(X),\\
 \det[e,h_{\mathrm{mat}}(X)e,\ldots,h_{\mathrm{mat}}(X)^{n}e]&=J_h(p_X)\det[e,Xe,\ldots,X^{n}e],
 \end{aligned}
\]
where
\[
 J_h(p)=\det\bigl(a_j^{h^k}(p)\bigr)_{0\le j,k\le n}.
\]
For a polynomial $p$ with distinct roots $\lambda_1,\ldots,\lambda_{n+1}$,
\[
 J_h(p)=\prod_{a<b}\frac{h(\lambda_b)-h(\lambda_a)}{\lambda_b-\lambda_a}.
\]
If $h$ is injective, then $J_h$ is nowhere zero, and $h_{\mathrm{mat}}$ preserves regular semisimplicity in both directions.
\item[(iv)] For every compact subset $K\subset U$ and integer $m\ge0$, there is a constant $C$ such that
\[
 \|D^m h_{\mathrm{mat}}(X)\|\le C(1+\|X\|)^{n(m+1)}
\]
whenever $\sigma(X)\subset K$.
\item[(v)] If $h:U\to U'$ is biholomorphic with inverse $\ell$, then the maps
\[
 h_{\mathrm{mat}}:\mathcal X_U\longrightarrow\mathcal X_{U'},\qquad
 \widehat h:\mathscr A_U\longrightarrow\mathscr A_{U'}
\]
are biholomorphic, with inverses $\ell_{\mathrm{mat}}$ and $\widehat\ell$, respectively.
\end{enumerate}
\end{proposition}
\begin{proof}
(i) By Cayley--Hamilton,
\begin{equation}\label{eq:fc-resolvent}
 (zI-X)^{-1}=\frac{\sum_{j=0}^{n}q_j(z,p_X)X^j}{p_X(z)},
\end{equation}
where $\sum_j q_j(z,p_X)X^j$ is the polynomial divided difference of $p_X$ at $z$ and $X$; the $q_j$ are polynomials in $z$ and the coefficients of $p_X$. Substituting into the contour integral gives
\[
 a_j^h(p)=\frac{1}{2\pi i}\int_\Gamma h(z)\frac{q_j(z,p)}{p(z)}\,dz.
\]
The contours can be kept fixed locally in $p$, so the coefficients are holomorphic. Equivariance and compatibility with $\dagger$ follow from the integral formula.

(ii) Applying (i) to $h^k$ and using $(h^k)_{\mathrm{mat}}(X)=h_{\mathrm{mat}}(X)^k$, we see that the traces of the first $n+1$ powers and the first $n$ distinguished moments of $h_{\mathrm{mat}}(X)$ are holomorphic functions of $\operatorname{inv}(X)$. Newton's identities recover the characteristic polynomial from the traces. This defines $\widehat h$, uniquely since $\mathscr A_U=\operatorname{inv}(\mathcal X_U)$.

(iii) Applying (i) to $h^k$ for $0\le k\le n$ gives both determinant identities. For distinct roots of $p$, evaluating these polynomials at the roots gives the matrix identity
\[
 (\lambda_a^j)_{a,j}\,(a_j^{h^k}(p))_{j,k}=(h(\lambda_a)^k)_{a,k},
\]
with $1\le a\le n+1$ and $0\le j,k\le n$. Taking Vandermonde determinants gives the formula for $J_h$. At coincident roots the corresponding divided difference is replaced by $h'(\lambda)$, by continuity. If $h$ is injective, these factors are nonzero.

(iv) For $\sigma(X)\subset K$, the characteristic polynomials range over a compact set. Finitely many choices of locally fixed contours suffice. On these contours \eqref{eq:fc-resolvent} gives $\|(zI-X)^{-1}\|\le C_K(1+\|X\|)^{n}$. The $m$-th derivative of the resolvent is a sum of products of $m+1$ resolvent factors alternating with the matrix increments. The asserted estimate follows from the integral formula.

(v) The spectral mapping and composition properties of holomorphic functional calculus \cite[Chapter~1]{Higham} show that $h_{\mathrm{mat}}$ and $\ell_{\mathrm{mat}}$ are mutually inverse. The assertion for $\widehat h$ and $\widehat\ell$ follows from (ii) and the surjectivity of the invariant maps onto $\mathscr A_U$ and $\mathscr A_{U'}$.
\end{proof}

We now apply the proposition to construct exponential coordinates on the common complexification. Put
\[
 \begin{aligned}
 \mathcal S_\pi&=\{z\in\C:-\pi<\Re z<\pi\},\\
 \mathcal X_\pi&=\{X\in\operatorname{Mat}_{n+1}(\C):\sigma(X)\subset\mathcal S_\pi\}.
 \end{aligned}
\]
For $\xi\in U(1)$, let
\[
 \mathcal Z_\xi=\{Z\in\mathrm{GL}_{n+1}(\C):\sigma(Z)\cap\xi\R_{>0}=\varnothing\}.
\]
Consider the maps
\[
 \begin{aligned}
 g_\xi:\mathcal X_\pi&\longrightarrow\mathcal Z_\xi,&X&\longmapsto-\xi\exp(-iX),\\
 L_\xi:\mathcal Z_\xi&\longrightarrow\mathcal X_\pi,&Z&\longmapsto i\operatorname{Log}(-\xi^{-1}Z),
 \end{aligned}
\]
where $\operatorname{Log}$ denotes the principal matrix logarithm. These are the matrix maps of mutually inverse scalar biholomorphisms.

Put
\[
 \mathscr A_{\pi,\C}=\operatorname{inv}(\mathcal X_\pi),\qquad
 \mathscr A_{\xi,\C}=\operatorname{inv}(\mathcal Z_\xi).
\]
These are the open subsets of $\mathscr A^{\mathrm{Lie}}_{\C}$ and $\mathscr A_{\C}$ consisting of tuples $(p,m_1,\ldots,m_{n})$ for which all roots of $p$ lie in $\mathcal S_\pi$ and no root of $p$ lies on $\xi\R_{>0}$, respectively. Applying \Cref{prop:fc}(v) with
\[
 U=\mathcal S_\pi,\qquad U'=\C\setminus\xi\R_{\geq0},\qquad h(z)=-\xi e^{-iz},
\]
we obtain the commutative diagram
\[
\begin{tikzcd}[row sep=large,column sep=large]
 \mathcal X_\pi \arrow[r,"g_\xi","\sim"'] \arrow[d,"\operatorname{inv}"']
 & \mathcal Z_\xi \arrow[d,"\operatorname{inv}"]\\
 \mathscr A_{\pi,\C} \arrow[r,"\widehat g_\xi","\sim"']
 & \mathscr A_{\xi,\C}.
\end{tikzcd}
\]
in which both horizontal maps are biholomorphic.

We now restrict the construction to the linear and unitary sides. Put
\[
 \mathcal X_{\pi,L}=\mathcal X_\pi\cap\operatorname{Mat}_{n+1}(\R),\qquad
 \mathcal X_{\pi,\mathrm{sa}}=\{M\in\mathcal X_\pi:M^*=M\}.
\]
We use the same notation $g_\xi$ for its restrictions to $\mathcal X_{\pi,L}$ and $\mathcal X_{\pi,\mathrm{sa}}$.

\begin{lemma}\label{lem:spectralchart}
Fix $\xi\in U(1)$.
\begin{enumerate}
\item[(i)] The maps
\[
 \begin{aligned}
 g_\xi:\mathcal X_{\pi,L}&\longrightarrow S_{n+1}\cap\mathcal Z_\xi,\\
 g_\xi:\mathcal X_{\pi,\mathrm{sa}}&\longrightarrow U(V)\cap\mathcal Z_\xi
 \end{aligned}
\]
are real analytic isomorphisms, with inverses given by the respective restrictions of $L_\xi$.
\item[(ii)] These restrictions are equivariant under conjugation by $\mathrm{GL}_{n}(\R)$ and $\mathsf{H}$, respectively. They preserve stabilizers and regular semisimplicity.
\item[(iii)] The following diagram, with $\widehat g_\xi$ as above, is commutative:
\[
\begin{tikzcd}[row sep=large, column sep=large]
\mathcal X_{\pi,L}
  \arrow[r,"g_\xi","\sim"']
  \arrow[d,"\operatorname{inv}"']
& S_{n+1}\cap\mathcal Z_\xi
  \arrow[d,"\operatorname{inv}"]
\\
\mathscr A_{\pi,\C}
  \arrow[r,"\widehat g_\xi","\sim"']
& \mathscr A_{\xi,\C}
\\
\mathcal X_{\pi,\mathrm{sa}}
  \arrow[r,"g_\xi","\sim"']
  \arrow[u,"\operatorname{inv}"]
& U(V)\cap\mathcal Z_\xi
  \arrow[u,"\operatorname{inv}"']
\end{tikzcd}
\]
In particular, regular semisimple elements $Y$ and $M$ match if and only if $-\xi e^{-iY}$ and $-\xi e^{-iM}$ match.
\end{enumerate}
\end{lemma}
\begin{proof}
(i) For $h(z)=-\xi e^{-iz}$, we have $h^\dagger=1/h$. Thus \Cref{prop:fc}(i) gives
\[
 g_\xi(X^\dagger)=(g_\xi(X)^\dagger)^{-1}.
\]
Since $g_\xi$ is biholomorphic, it identifies the fixed-point loci of the respective involutions. Taking $\dagger$ to be complex conjugation and hermitian adjunction gives the asserted real analytic isomorphisms.

(ii) Equivariance and preservation of regular semisimplicity follow from \Cref{prop:fc}(i) and (iii). Equivariance and bijectivity imply preservation of stabilizers.

(iii) The diagram follows by restriction from the preceding diagram. Since $\widehat g_\xi$ is injective, matching is preserved in both directions.
\end{proof}

Let $\mathcal U\subset\mathscr A_{\xi,\C}$ be open. Restrict the targets of the two real restrictions of $g_\xi$ to the inverse images of $\mathcal U$ under $\operatorname{inv}$, and their domains to the inverse images of $\widehat g_\xi^{-1}(\mathcal U)$. We call the resulting pair of isomorphisms a \emph{matching exponential chart} over $\mathcal U$.

As $\xi$ varies over $U(1)$, the open subsets $\mathscr A_{\xi,\C}$ cover $\mathscr A_{\C}$, since the roots of any polynomial $p$ can be avoided by choosing a suitable ray $\xi\R_{>0}$.

The exponential charts also identify the incidence loci needed for pulling back the diagonal Green current.
\begin{lemma}\label{lem:incidence}
The biholomorphism
\[
 \mathcal X_\pi\times D\longrightarrow\mathcal Z_\xi\times D,
 \qquad (M,\ell)\longmapsto(-\xi e^{-iM},\ell),
\]
identifies the incidence loci $M\ell\subseteq\ell$ and $g\ell=\ell$ in the respective spaces. In both cases the section given by the induced map $\ell\to V/\ell$ is transverse to zero, and the incidence locus is smooth of complex codimension $n$.
\end{lemma}
\begin{proof}
Holomorphic functional calculus and its inverse preserve invariant lines, so the biholomorphism identifies the two loci. For fixed $\ell$, differentiation in the matrix direction is the surjection $\dot M\mapsto \dot M|_\ell\bmod\ell$ from $\operatorname{End}_{\C}(V)$ to $\operatorname{Hom}(\ell,V/\ell)$. The same holds on the open set of invertible matrices. This proves transversality.
\end{proof}

For a cutoff on either space of invariants, we also write $\vartheta(M)$, $\vartheta(g)$, and so on for its pullback by the invariant map, using the matching chart to identify the invariant parameters when necessary.

\subsection{Green currents from superconnections}\label{subsec:superconnection}
We use the superconnection construction of Bismut--Gillet--Soul\'e \cite[Theorem~1.15]{BGS1}, with the conventions of \cite[Section~2.1]{GS}. Put $d^c=\frac{i}{4\pi}(\bar\partial-\partial)$, so that $\ddc=\frac{i}{2\pi}\partial\bar\partial$.

Let $F$ be a hermitian holomorphic vector bundle of rank $r\ge1$ on a complex manifold $X$ and $s$ a holomorphic section. On $\bigwedge F^\vee$ with its induced metric, let $\nabla$ be the Chern connection, $\iota_s$ contraction by $s$, and $\iota_s^*$ its adjoint. Put
\[
 \nabla_s=\nabla+i\sqrt{2\pi}(\iota_s+\iota_s^*),\qquad
 \varphi^o(F,s)=\operatorname{tr}_s(e^{\nabla_s^2}),\qquad
 \nu^o(F,s)=\operatorname{tr}_s(Ne^{\nabla_s^2}),
\]
where $\nabla_s$ is the Koszul superconnection, products are graded, $\operatorname{tr}_s$ is the supertrace (even minus odd trace), and the number operator $N$ acts by $-k$ on $\bigwedge^k F^\vee$. Write $[2k]$ for the $(k,k)$-component of the forms $\varphi^o,\nu^o$. Off the zero locus $Z(s)$, put
\[
 \mathfrak g^o(F,s)=\left(\frac{i}{2\pi}\right)^{r-1}
 \int_1^\infty\nu^o(F,\sqrt{t}\,s)_{[2r-2]}\frac{dt}{t}.
\]
\begin{proposition}\label{prop:superconnection}
\begin{enumerate}
\item[(i)] Put $A_s=\iota_s+\iota_s^*$. For $t>0$, we have
\[
 \nabla_{\sqrt{t}\,s}^2=-2\pi t\|s\|^2I+i\sqrt{2\pi t}[\nabla,A_s]+\nabla^2,
\]
where the bracket is graded. For each $j\ge0$,
\[
 \begin{aligned}
 \varphi^o(F,\sqrt{t}\,s)_{[2j]}&=e^{-2\pi t\|s\|^2}\sum_{k=0}^{j}t^k a_{j,k}(F,s),\\
 \nu^o(F,\sqrt{t}\,s)_{[2j]}&=e^{-2\pi t\|s\|^2}\sum_{k=0}^{j}t^k b_{j,k}(F,s),
 \end{aligned}
\]
with smooth form coefficients homogeneous of degree $2k$ in $[\nabla,A_s]$. Off $Z(s)$, both forms tend to zero as $t\to\infty$, locally uniformly with all derivatives, and the integral defining $\mathfrak g^o$ converges in the same sense.
\item[(ii)] For $t>0$ and $k\ge1$, the transgression identity is
\[
 \partial\bar\partial\nu^o(F,\sqrt{t}\,s)_{[2k-2]}
 =-t\partial_t\varphi^o(F,\sqrt{t}\,s)_{[2k]}.
\]
For $s$ transverse to the zero section, $\mathfrak g^o(F,s)$ is locally integrable and
\[
 \ddc\mathfrak g^o(F,s)+[Z(s)]=\left(\frac{i}{2\pi}\right)^r\varphi^o(F,s)_{[2r]}.
\]
\item[(iii)] The forms $\varphi^o,\nu^o$ and, off the zero locus, $\mathfrak g^o$ are natural under holomorphic pullback and invariant under isomorphisms of hermitian holomorphic vector bundles preserving the sections.
\item[(iv)] For an orthogonal sum $F=F_1\oplus F_2$ and $s=(s_1,s_2)$, writing $\varphi_i^o=\varphi^o(F_i,s_i)$ and $\nu_i^o=\nu^o(F_i,s_i)$, we have
\[
 \varphi^o(F,s)=\varphi_1^o\wedge\varphi_2^o,\qquad
 \nu^o(F,s)=\nu_1^o\wedge\varphi_2^o+\varphi_1^o\wedge\nu_2^o.
\]
\end{enumerate}
\end{proposition}
\begin{proof}
(i) The square formula follows from $A_s^2=\|s\|^2I$; compare \cite[(2.1.8)--(2.1.10)]{GS}. The three summands have form degrees $0,1,2$, respectively. After factoring out $e^{-2\pi t\|s\|^2}$, each term contributing to $a_{j,k}$ or $b_{j,k}$ contains $2k$ degree-one factors and $j-k$ degree-two factors. On compact subsets of $X\setminus Z(s)$, $\|s\|^2$ is bounded below by a positive constant, so the exponential factor dominates every power of $t$, also after differentiation.

(ii) The transgression identity follows from \cite[Theorem~1.15]{BGS1}; see \cite[(2.1.12)]{GS} for our conventions. The Green equation and local integrability follow from \cite[Theorem~3.3]{BGS2} and \cite[Proposition~2.1.7]{GS}.

(iii) This follows from the corresponding functoriality of the Chern connection, contraction and adjoint; see \cite[Sections~2.1.2--2.1.5]{GS}.

(iv) These identities follow from the graded tensor product of the Koszul complexes and the additivity of $N$; compare \cite[Propositions~2.4.4(a) and~2.4.5(a)]{GS}.
\end{proof}

\subsection{Invariant Schwartz Green currents for the diagonal}\label{subsec:diaggreen}
We construct an invariant Schwartz Green current $G_\Delta$ for $\Delta_n$ with bounded-displacement support.

Write $(x,y)$ for a point of $D_n\times D_n$. Let $\mathcal L_x$ and $\mathcal L_y$ be the pullbacks of the tautological line bundle on $D_n$ under the first and second projections, respectively. Put $E_\Delta=\operatorname{Hom}(\mathcal L_y,V/\mathcal L_x)$ and define its holomorphic section $s_\Delta$ by
\[
 s_\Delta(x,y):\mathcal L_y\longrightarrow V/\mathcal L_x,
 \qquad v\longmapsto v\bmod\mathcal L_x.
\]
Its zero locus is the diagonal $\Delta_n\subset D_n\times D_n$. Equip the negative line with its sign-reversed metric and the quotient with the positive metric induced by the orthogonal complement. The resulting metric on $E_\Delta$ is denoted by $h$.

Choose an orthonormal basis $(e_0,\ldots,e_{n-1})$ of $W$ with squared norms $-1,1,\ldots,1$, with $e_0$ spanning $o$. With respect to the basis $(e_0,\ldots,e_{n-1},e)$ of $V$, identify $D_{n}$ with the unit ball in $\C^{n}$ by sending $x$ to the negative line $\C(1,x)$. In these coordinates $D=\{(\zeta,0):\|\zeta\|<1\}$. Write $\operatorname{ht}_D(\zeta)=(1-\|\zeta\|^2)^{-1}$ for the disc height. In the following metric formulas $*$ denotes the ordinary matrix conjugate transpose. Put $a_x=1-\|x\|^2$ and $a_y=1-\|y\|^2$. In these coordinates $s_\Delta$ is represented by $y-x$. The quotient norm of a vector $(0,\xi)$ modulo $\mathcal L_x$ is $|\xi|^2+|x^*\xi|^2/a_x$. Dividing by the norm $a_y$ of the tautological generator gives the metric
\[
 h=\frac{a_x I+xx^*}{a_xa_y},\qquad
 q_\Delta=\|s_\Delta\|_h^2=\frac{|1-x^*y|^2}{a_xa_y}-1.
\]

In particular, $q_\Delta(x,y)=\sinh^2 d(x,y)$ for the hyperbolic distance $d$. Thus Schwartz decay is equivalent to rapid decrease in $1+q_\Delta$, with all covariant derivatives.

\begin{lemma}\label{lem:displacement}
For a regular semisimple $g\in U(V)$, the map $i_g$ misses the diagonal, and there is a constant $c_g>0$ such that
\begin{equation}\label{eq:displacement}
 1+q_\Delta(i_g(\zeta))\ge c_g(1-\|\zeta\|^2)^{-2}\qquad(\zeta\in D).
\end{equation}
In particular, the period of any $(n-1,n-1)$-form smooth off the diagonal and having Schwartz decay converges absolutely on $i_g(D)$, and the inverse image of any bounded-displacement set is relatively compact in $D$.
\end{lemma}
\begin{proof}
If $g$ fixes a negative or null line $p$ in $W$, it preserves $p^\perp$, which contains $e$, contradicting the spanning condition for $e,ge,\ldots,g^{n}e$. In particular $i_g(D)$ misses the diagonal. For $v_\zeta=(1,\zeta,0)^\op$ the displacement formula gives
\[
 1+q_\Delta(i_g(\zeta))=\frac{|\langle v_\zeta,gv_\zeta\rangle|^2}{(1-\|\zeta\|^2)^2}.
\]
The numerator is nonzero on the closed ball: two negative vectors cannot be orthogonal, and two orthogonal null vectors in signature $(n,1)$ span the same line, which would give a fixed null line. Compactness gives \eqref{eq:displacement}. Both components of $i_g$ are isometric embeddings, so the pullback preserves the decay estimate up to a constant. The estimate and the formula for $\omega$ imply absolute convergence (choose decay of order greater than $n-1$ in the distance) and relative compactness of the indicated inverse images.
\end{proof}

The section $s_\Delta$ is transverse to the zero section, with zero locus $\Delta_n$ of multiplicity one. Put $G_{s_\Delta}=\mathfrak g^o(E_\Delta,s_\Delta)$. By \Cref{prop:superconnection}(i)--(iii), $G_{s_\Delta}$ is smooth off $\Delta_n$, is invariant under the diagonal action of $U(V)$ and satisfies
\begin{equation}\label{eq:green}
 \ddc G_{s_\Delta}+[\Delta_{n}]=\Omega_{s_\Delta},
\end{equation}
where $\Omega_{s_\Delta}$ is a smooth $(n,n)$-form.

To ensure Schwartz decay, fix $\chi_{\rm pl}\in C_c^\infty(\R_{\geq 0})$ equal to one near zero and put
\[
 G_\Delta=\chi_{\rm pl}(q_\Delta)G_{s_\Delta}.
\]
By \eqref{eq:green}, $\ddc G_\Delta+[\Delta_{n}]$ is smooth: near the diagonal the cutoff is one, and away from it the current is a smooth form. The cutoff is invariant under the diagonal unitary action and vanishes for sufficiently large hyperbolic distance. Thus $G_\Delta$ is an invariant Schwartz Green current. Its bounded-displacement support is convenient for the local comparisons in the following sections. Write $H(g)=H(g,G_\Delta)$ and $H(\delta)=H(\delta,G_\Delta)$.

\section{Comparison of Green periods}\label{sec:geometry}
In this section, we prove the geometric comparison of Green periods in arbitrary dimension. We first introduce the Green period $P$. After recalling a regularization theorem for currents, we compare the two Green currents. Finally, we extend the comparison to arbitrary invariant Schwartz Green currents for the diagonal.

\subsection{The incidence Green period}\label{subsec:incidence-period}
By \Cref{lem:incidence}, for $M\in\mathcal X_{\pi,\mathrm{sa}}$ the inverse image of the diagonal under $i_{e^{-iM}}$ is the locus of lines $\ell\in D$ satisfying $M\ell\subseteq\ell$. For any self-adjoint endomorphism $M$ of $V$, define the section $s_M$ of $\operatorname{Hom}(\mathcal L,V/\mathcal L)$, where $\mathcal L$ is the tautological line bundle on $D$, by
\[
 s_M(\ell):\ell\longrightarrow V/\ell,\qquad v\longmapsto Mv\bmod\ell.
\]
For $M\in\mathcal X_{\pi,\mathrm{sa}}$, its zero locus is the incidence locus just described. Since $\mathcal L\subset W$, the decomposition $V=W\oplus\C e$ gives
\[
 \operatorname{Hom}(\mathcal L,V/\mathcal L)
 =\operatorname{Hom}(\mathcal L,\C e)\oplus\operatorname{Hom}(\mathcal L,W/\mathcal L).
\]
Write the self-adjoint matrix in blocks with respect to this decomposition of $V$:
\[
 M=\begin{pmatrix}B&u\\u^*&d\end{pmatrix}.
\]
Then $s_M=(s_1,s_2)$, where, identifying $\C e$ with $\C$,
\[
 s_1(M,\ell)=u^*|_\ell,\qquad s_2(M,\ell)=B|_\ell\bmod\ell.
\]
Put $E_{\mathrm{inc}}=\operatorname{Hom}(\mathcal L,V/\mathcal L)$. Equip $\mathcal L$ with its sign-reversed metric, $\C e$ with its given metric, and $W/\mathcal L$ with the positive quotient metric, and give $E_{\mathrm{inc}}$ the induced orthogonal-sum metric. Put $q_i=\|s_i\|^2$ and $q=q_1+q_2$.

\begin{lemma}\label{lem:incidence-nonvanishing}
Let $M$ be regular semisimple and self-adjoint.
\begin{enumerate}
\item[(i)] The vector $u$ is cyclic for $B$.
\item[(ii)] The section $s_M$ is nowhere zero on $D$. In particular, the zero loci of $s_1$ and $s_2$ are disjoint.
\end{enumerate}
\end{lemma}
\begin{proof}
(i) By cyclicity of $e$ for $M$, the vectors $e,Me,\ldots,M^ne$ span $V$. The projection of $M^je$ to $W$ for $1\le j\le n$ is $B^{j-1}u$ plus a linear combination of lower powers of $B$ applied to $u$. Hence $u,Bu,\ldots,B^{n-1}u$ span $W$.

(ii) If $s_M(\ell)=0$, then $M\ell\subseteq\ell$. By self-adjointness, $M$ preserves $\ell^\perp$. Since $e\in\ell^\perp$, this contradicts the cyclicity of $e$ for $M$.
\end{proof}
By the superconnection construction of \Cref{subsec:superconnection}, define the \emph{incidence Green current} by
\begin{equation}\label{eq:simultaneous}
 \mathfrak A_M=\mathfrak g^o(E_{\mathrm{inc}},2s_M)=\int_1^\infty\Psi_M(\upsilon)\frac{d\upsilon}{\upsilon},
\end{equation}
where
\[
 \Psi_M(\upsilon)=\left(\frac{i}{2\pi}\right)^{n-1}\nu^o(E_{\mathrm{inc}},2\sqrt{\upsilon}s_M)_{[2(n-1)]}.
\]
By \Cref{prop:superconnection}(i), the factor $2$ gives the Gaussian factor $e^{-8\pi\upsilon q}$ needed in the analytic comparison. The same formula defines a smooth form wherever $s_M\ne0$, including for nonregular parameters. For regular semisimple $M$, define the incidence Green period by
\[
 P(M)=\int_D\mathfrak A_M.
\]
Its convergence is proved in \Cref{cor:P-converges} below.

For $\ell\in D$, let $N(M,\ell)$ be the Frobenius norm of $M$ in an orthonormal basis of $V$ with first vector spanning $\ell$. Such bases differ by a compact unitary group, so $N^2$ is smooth and invariant under the joint action of $\mathsf H$.

Put $\|M\|=N(M,o)$ and use the same notation for the corresponding Frobenius norm on endomorphisms of $W$. Define the group height by
\[
 \operatorname{ht}(h)=1+\|h\|+\|h^{-1}\|,\qquad h\in\mathsf H.
\]
Norms of differential forms on $D$ are induced by its invariant hermitian metric. Put $Q(M)=\tr M^2$, and use the same notation for the corresponding polynomial on the Lie algebra invariant space. In an orthonormal basis with first vector spanning $\ell$, a self-adjoint matrix has the form
\[
 M=\begin{pmatrix}a&b^*\\-b&C\end{pmatrix},\qquad a\in\R,\quad C=C^*,
\]
where $*$ denotes the ordinary matrix conjugate transpose. The squared norm of $s_M$ is $\|b\|^2$. Subtraction of $Q=a^2+\tr C^2-2\|b\|^2$ from $N^2=a^2+\tr C^2+2\|b\|^2$ gives
\begin{equation}\label{eq:normid}
 N^2-Q=4q.
\end{equation}
\begin{lemma}\label{lem:proper}
For regular semisimple self-adjoint $M$, there are constants $C,m>0$, locally uniform in $M$, such that
\[
 \operatorname{ht}(h)\le C(1+N(M,ho))^m,\qquad h\in\mathsf H.
\]
In particular, $\ell\mapsto N(M,\ell)$ is proper on $D$.
\end{lemma}
\begin{proof}
By \Cref{lem:incidence-nonvanishing}(i), the matrix $K_M=[u,Bu,\ldots,B^{n-1}u]$ is invertible. The columns of $h^{-1}K_M$ are polynomial expressions in the blocks of $h^{-1}Mh$. Thus $h^{-1}=(h^{-1}K_M)K_M^{-1}$ has polynomial growth in $N(M,ho)$, locally uniformly in $M$; unitarity gives the same bound for $h$. Since $\operatorname{ht}$ is proper on $\mathsf H$, the properness assertion follows.
\end{proof}
\Needspace{6\baselineskip}
\begin{lemma}\label{lem:gaussian-bound}
Let $M$ range over the real vector space of self-adjoint endomorphisms of $V$, with fixed real linear coordinates.
\begin{enumerate}
\item[(i)] There are polynomial maps $p_0,\ldots,p_{n-1}$ with values in $\Lambda^{n-1,n-1}T_o^*D$ and $\deg p_k\le 2k$, such that for $\upsilon>0$,
\[
 \Psi_M(\upsilon)|_o=e^{-8\pi\upsilon q(M,o)}\sum_{k=0}^{n-1}\upsilon^k p_k(M).
\]
\item[(ii)] For every $\epsilon>0$ and matrix multi-index $\alpha$ there is a constant $C_{\alpha,\epsilon}$ such that, on $q(M,o)\ge\epsilon$,
\[
 \|\partial_M^\alpha\mathfrak A_M|_o\|
 \le C_{\alpha,\epsilon}(1+\|M\|)^{2(n-1)+|\alpha|}e^{-8\pi q(M,o)}.
\]
\end{enumerate}
\end{lemma}
\begin{proof}
(i) Apply \Cref{prop:superconnection}(i) to $F=E_{\mathrm{inc}}$ and $s=2s_M$. Since $s_M$ depends linearly on $M$, the degree-one term $i\sqrt{2\pi}[\nabla,\iota_{2s_M}+\iota_{2s_M}^*]$ is real-linear in $M$, while the curvature is independent of $M$. Evaluating the polynomial expansion at $o$ and multiplying by $(i/2\pi)^{n-1}$ gives the assertion, since $\|2s_M\|^2=4q$.

(ii) Since $q(M,o)$ is quadratic in $M$, each matrix derivative either differentiates a polynomial coefficient or multiplies it by $\upsilon$ times a linear form. Thus $\partial_M^\alpha\Psi_M(\upsilon)|_o$ is the Gaussian times a polynomial of degree at most $n-1+|\alpha|$ in $\upsilon$ and at most $2(n-1)+|\alpha|$ in $M$. For $m\ge0$ and $q\ge\epsilon$, the substitution $\upsilon=1+w$ gives
\[
 \int_1^\infty\upsilon^m e^{-8\pi\upsilon q}\frac{d\upsilon}{\upsilon}
 =e^{-8\pi q}\int_0^\infty (1+w)^{m-1}e^{-8\pi wq}\,dw
 \le C_{m,\epsilon}e^{-8\pi q}.
\]
These bounds justify differentiating the transgression integral on the open set $q(M,o)>0$ and give (ii).
\end{proof}

\begin{corollary}\label{cor:P-converges}
The integral defining $P(M)$ converges absolutely for every regular semisimple self-adjoint $M$. It defines a smooth function on the regular semisimple locus of the space of self-adjoint endomorphisms of $V$.
\end{corollary}
\begin{proof}
Fix a compact set $\mathcal K$ of regular semisimple self-adjoint matrices. We first show that $q$ has a positive lower bound on $\mathcal K\times D$. Otherwise there are $M_j\in\mathcal K$ and $\ell_j=h_jo$ with $q(M_j,\ell_j)\to0$. By \eqref{eq:normid}, $N(M_j,\ell_j)^2=Q(M_j)+4q(M_j,\ell_j)$ is bounded, so \Cref{lem:proper} places $h_j$ in a relatively compact subset of $\mathsf H$. Passing to a subsequence yields $M_j\to M\in\mathcal K$ and $\ell_j\to\ell\in D$ with $q(M,\ell)=0$, contradicting \Cref{lem:incidence-nonvanishing}(ii). Hence $q\ge\epsilon>0$ on $\mathcal K\times D$.

For $\ell\in D$ with ball coordinate $\zeta$, choose a representative $h_\ell\in\mathsf H$ with $\ell=h_\ell o$. The Cartan decomposition gives $\operatorname{ht}(h_\ell)\asymp(1-\|\zeta\|^2)^{-1/2}$ (one may take the Cartan representative up to compact factors). By equivariance,
\[
 \mathfrak A_M|_\ell=(h_\ell^{-1})^*(\mathfrak A_{M'}|_o),\qquad M'=h_\ell^{-1}Mh_\ell,
\]
with $q(M',o)=q(M,\ell)$ and $\|M'\|=N(M,\ell)$. Conjugation is linear in $M$ with operator norm bounded by $\operatorname{ht}(h_\ell)^2$. \Cref{lem:gaussian-bound}(ii) therefore gives, in the invariant norm at $\ell$,
\[
 \|\partial_M^\alpha\mathfrak A_M|_\ell\|
 \le C\operatorname{ht}(h_\ell)^{2|\alpha|}(1+N)^{2(n-1)+|\alpha|}e^{-8\pi q(M,\ell)}.
\]
On $\mathcal K$, $Q$ is bounded, so $q\ge N^2/4-C$; by \Cref{lem:proper}, $\operatorname{ht}(h_\ell)\le C(1+N)^m$. Consequently, for every $k\ge0$,
\[
 \|\partial_M^\alpha\mathfrak A_M|_\ell\|
 \le C_k\operatorname{ht}(h_\ell)^{-k}\le C'_k(1-\|\zeta\|^2)^{k/2}.
\]
The invariant volume has density proportional to $(1-\|\zeta\|^2)^{-n}$, so the last bound is integrable for $k>2n-2$, uniformly on $\mathcal K$. Dominated convergence gives absolute convergence and permits all parameter derivatives under the integral.
\end{proof}

Recall from \Cref{subsec:matrix} that $\mathcal X_{\pi,\mathrm{sa}}$ is the self-adjoint locus in $\mathcal X_\pi$ and that $\mathscr A_{\pi,\C}=\operatorname{inv}(\mathcal X_\pi)$. For a function $\vartheta$ on $\mathscr A_{\pi,\C}$, write $\vartheta(M)=\vartheta(\operatorname{inv}(M))$ for its pullback to $\mathcal X_{\pi,\mathrm{sa}}$. This pullback is $\mathsf H$-invariant. Compact support of $\vartheta$ refers to its support on the space of invariants, not to the support of its pullback on the matrix space.

\begin{theorem}\label{thm:geometric}
For every invariant Schwartz Green current $G$ and every $\vartheta\in C_c^\infty(\mathscr A_{\pi,\C})$ there exists a Schwartz function $f_0$ on the real vector space of self-adjoint endomorphisms of $V$, supported in $\operatorname{inv}^{-1}(\operatorname{supp}\vartheta)$, such that for every regular semisimple $M\in\mathcal X_{\pi,\mathrm{sa}}$,
\[
 \vartheta(M)\bigl(H(e^{-iM},G)-P(M)\bigr)
 =\int_{\mathsf{H}} f_0(h^{-1}Mh)\,dh.
\]
\end{theorem}

We prove \Cref{thm:geometric} in \Crefrange{subsec:geometry-fixed}{subsec:geometry-independence}, using the decay estimates above and the regularization result of \Cref{subsec:regularization}. \Cref{thm:geometric-intro} follows by choosing $\vartheta$ equal to one on a neighborhood of $\operatorname{inv}(0)$.

\subsection{Regularization of invariant currents}\label{subsec:regularization}
We use the following equivariant version of the regularization theorem of Gillet--Soul\'e.
\begin{lemma}\label{lem:homotopy}
Let $p\ge1$ and let $J$ be a real Lie group acting holomorphically on a complex manifold $X$, and suppose that $J$ has a cocompact lattice $\Gamma$ acting freely and properly on $X$. Let $Z\subset X$ be closed and $J$-invariant, and let $T$ be a $J$-invariant $(p,p)$-current on $X$, smooth outside $Z$, with $\ddc T$ smooth. Then there are a $J$-invariant smooth $(p,p)$-form $\mathcal R$ on $X$ and $J$-invariant smooth forms $U_1,U_2$ of types $(p-1,p),(p,p-1)$, respectively, on $X\setminus Z$, satisfying
\[
 T=\mathcal R+\partial U_1+\bar\partial U_2\qquad\text{on }X\setminus Z.
\]
\end{lemma}
\begin{proof}
Apply \cite[Theorem~1.2.2(i), p.~101]{GilletSoule} on $\Gamma\backslash X$ to obtain a smooth form $\mathcal R_0$ such that $T-\mathcal R_0$ belongs to $\operatorname{Im}\partial+\operatorname{Im}\bar\partial$ in the space of currents, taking the $(p,p)$ component of $\mathcal R_0$. Apply part (ii) of the same theorem on $\Gamma\backslash(X\setminus Z)$ to obtain smooth forms $U_{1,0},U_{2,0}$ with $T-\mathcal R_0=\partial U_{1,0}+\bar\partial U_{2,0}$ there, taking their $(p-1,p)$ and $(p,p-1)$ components. Since $T$ and $Z$ are $J$-invariant, averaging the pullbacks of the lifted forms over $\Gamma\backslash J$ with its invariant probability measure gives the required invariant decomposition on $X\setminus Z$; compactness of the quotient preserves smoothness on the respective domains.
\end{proof}

\subsection{Comparison of Green currents}\label{subsec:geometry-fixed}
We now compare the incidence Green current with the pullback of the diagonal Green current $G_\Delta$. To make this comparison uniformly in $M$, we work on the product space
\[
 X=\operatorname{End}_{\C}(V)\times D,
\]
with the $\mathsf H$-action $h\cdot(M,\ell)=(hMh^{-1},h\ell)$. Let $p_D:X\to D$ be the projection. On the pullback hermitian bundle $p_D^*E_{\mathrm{inc}}$, define the universal section $s(M,\ell)=M|_\ell\bmod\ell$. Unlike the bundle, the section $s$ is not pulled back from $D$. It depends holomorphically on $M$ and its restriction to $\{M\}\times D$ is $s_M$. Differentiation in the matrix direction is surjective, as in the proof of \Cref{lem:incidence}. Thus $s$ is transverse to the zero section, and its zero locus $Z$ is smooth of complex codimension $n$. Using the superconnection construction of Green currents $\mathfrak g^o(F,s)$ in \Cref{subsec:superconnection}, put
\[
 \mathfrak A=\mathfrak g^o(p_D^*E_{\mathrm{inc}},2s).
\]
By transversality and \Cref{prop:superconnection}(i)--(ii), it is locally integrable, smooth off $Z$, and satisfies
\begin{equation}\label{eq:incidence-green}
 \ddc\mathfrak A+[Z]=\Omega_s,
\end{equation}
where $\Omega_s$ is a smooth $(n,n)$-form.
By \Cref{prop:superconnection}(iii), $\mathfrak A$ is invariant under the joint action of $\mathsf H$ and, for the embedding $j_M:D\to X$, $\ell\mapsto(M,\ell)$, we have $j_M^*\mathfrak A=\mathfrak A_M$ wherever $s_M\ne0$.

Let
\[
 X'=\{(M,\ell)\in X:M\in\mathcal X_\pi,\ e^{-iM}\ell\in D_n\}.
\]
This is an open $\mathsf H$-invariant subset of $X$ containing $\mathcal X_{\pi,\mathrm{sa}}\times D$. The map
\[
 \Phi_X:X'\longrightarrow D_{n}\times D_{n},\qquad (M,\ell)\longmapsto(\ell,e^{-iM}\ell)
\]
is holomorphic and $\mathsf H$-equivariant, where $\mathsf H$ acts diagonally on $D_n\times D_n$.

By \Cref{lem:incidence}, the pulled-back diagonal section $\Phi_X^*s_\Delta$ is regular with zero locus $Z\cap X'$ of multiplicity one. Put
\[
 \mathfrak B=(\chi_{\rm pl}\circ q_\Delta\circ\Phi_X)\,\mathfrak g^o(\Phi_X^*E_\Delta,\Phi_X^*s_\Delta).
\]
As in \Cref{subsec:diaggreen}, this is an $\mathsf H$-invariant Green current for $Z\cap X'$ satisfying
\[
 \ddc\mathfrak B+[Z\cap X']=\Omega_B,
\]
where $\Omega_B$ is a smooth $(n,n)$-form.
By \Cref{prop:superconnection}(iii), $\mathfrak B=\Phi_X^*G_\Delta$ on $X'\setminus Z$.

Thus, by \eqref{eq:incidence-green}, the $\mathsf H$-invariant current
\[
 T=\mathfrak B-\mathfrak A|_{X'}
\]
is smooth on $X'\setminus Z$ and has smooth $\ddc T=\Omega_B-\Omega_s|_{X'}$.

Take a torsion-free cocompact lattice $\Gamma\subset\mathsf{H}$, which exists by Borel and Selberg's lemma \cite{Borel,Selberg}. Its action on $D$, hence on $X'$, is free and proper. Apply \Cref{lem:homotopy} on $X'$ with the closed subset $Z\cap X'$. We obtain an invariant smooth form $\mathcal R$ on $X'$ and invariant smooth forms $U_1,U_2$ off $Z$, satisfying $T=\mathcal R+\partial U_1+\bar\partial U_2$ there.

We now modify $\mathcal R$ near infinity so that it has rapid decay and its integral on each regular fibre is $H(e^{-iM})-P(M)$.

\subsection{Orbital integral of the difference}\label{subsec:geometry-orbital}
Fix $\vartheta\in C_c^\infty(\mathscr A_{\pi,\C})$. Choose a compact neighborhood $C$ of $\operatorname{supp}\vartheta$ in $\mathscr A_{\pi,\C}$, and positive numbers $R_1<R_2$ with $R_1^2>\sup_{C}|Q|$. Let $\chi_1$ be a smooth function of $N^2$ equal to one for $N\le R_1$ and zero for $N\ge R_2$. For self-adjoint $M$ with $\operatorname{inv}(M)\in\operatorname{int}C$, define
\[
 \mathcal E_M=\begin{cases}
 j_M^*\mathcal R,& N(M,\ell)<R_1,\\
 j_M^*T-\partial_D(\chi_1 j_M^*U_1)-\bar\partial_D(\chi_1 j_M^*U_2),& q(M,\ell)>0.
 \end{cases}
\]
These two open sets cover
\[
 \{M=M^*: \operatorname{inv}(M)\in\operatorname{int}C\}\times D,
\]
since $N\ge R_1$ implies $4q=N^2-Q>0$ by \eqref{eq:normid}. The definitions agree on their overlap because $\chi_1=1$ there. Thus $\mathcal E_M$ is jointly smooth and equivariant, without restricting singular currents to degenerate fibres.

For regular semisimple $M$ the fibre misses $Z$, and the restricted cutoff primitives have compact support by \Cref{lem:proper}. Stokes and the definition of $P$ give
\[
 \int_D\mathcal E_M=H(e^{-iM})-\int_Dj_M^*\mathfrak A=H(e^{-iM})-P(M).
\]
Define $f_0(M)$ by $f_0(M)\omega|_{o}=\vartheta(M)\mathcal E_M|_{o}$ and extend it by zero outside the self-adjoint locus over $\operatorname{int}C$. Since $\operatorname{supp}\vartheta\subset\operatorname{int}C$, the extension is smooth and has the asserted invariant support. By \eqref{eq:unfolding},
\[
 \int_{\mathsf{H}} f_0(h^{-1}Mh)\,dh=\vartheta(M)\bigl(H(e^{-iM})-P(M)\bigr).
\]
It remains to check the Schwartz property. At the base point $o$ the regularization affects only the bounded matrix set $N\le R_2$ over $C$. Since $\mathcal E_M$ is jointly smooth, no separate estimates for the regularizing forms are needed there. In the geometric term, bounded displacement confines $-e^{-iM}$ to a compact subset of $U(V)$, since the stabilizer of a negative line is compact. Intersecting with the inverse image of $C$ in spectral coordinates keeps the spectrum in a compact subset of the group chart, so its logarithm is bounded by continuity on this compact set. Hence the geometric term vanishes for large $N$ on the invariant support. In the Gaussian term, $Q$ is bounded there and \eqref{eq:normid} gives $q\gg N^2$ for large $N$. \Cref{lem:gaussian-bound}(ii) bounds all matrix derivatives of $\mathfrak A_M$ at $o$ there by a polynomial in $N$ times a decaying Gaussian. The same is true after multiplying by $\vartheta$, since the invariants are polynomial in $M$. Thus $f_0$ is Schwartz. This proves \Cref{thm:geometric} for $G=G_\Delta$.

\subsection{Change of Green current}\label{subsec:geometry-independence}
\begin{proposition}\label{prop:green-independence}
For arbitrary $n\ge2$, let $G$ be an invariant Schwartz Green current for $\Delta_n$. There exists $\bar f_G\in\mathcal S(U(V))$ such that, for every regular semisimple $g\in U(V)$,
\[
 H(g,G)-H(g)=\Orb_{\mathsf{H}}(g,\bar f_G).
\]
If $G$ has bounded-displacement support, $\bar f_G$ can be chosen compactly supported.
\end{proposition}
\begin{proof}
Put $T=G-G_\Delta$, which is smooth off the diagonal and has smooth $\ddc T$. Applying \Cref{lem:homotopy} with $J=U(V)$, $X=D_n\times D_n$ and $Z=\Delta_n$, in bidegree $(n-1,n-1)$ using a torsion-free cocompact lattice in $U(V)$ (which exists by \cite{Borel,Selberg} and acts freely and properly on $D_n$), gives an invariant smooth form $\mathcal R$ and invariant smooth forms $U_1,U_2$ off $\Delta_n$ with $T=\mathcal R+\partial U_1+\bar\partial U_2$ there. Choose $\chi\in C_c^\infty([0,1))$ equal to one near zero. Define $\mathcal R'$ off $\Delta_n$ by
\[
 \mathcal R'=T-\partial(\chi(q_\Delta)U_1)-\bar\partial(\chi(q_\Delta)U_2).
\]
It equals $\mathcal R$ where $\chi=1$, so extends smoothly across the diagonal, and equals $T$ for $q_\Delta\ge1$. Thus $\mathcal R'$ has Schwartz decay. For regular semisimple $g$, \Cref{lem:displacement} gives convergence and compact support of the restricted cutoff primitives. Stokes gives
\[
 \int_D i_g^*\mathcal R'=H(g,G)-H(g).
\]
Define $\bar f_G(g)$ by $(i_g^*\mathcal R')|_o=\bar f_G(g)\omega|_o$. The family $i_g^*\mathcal R'$ satisfies the equivariance in \eqref{eq:unfolding}, so
\[
 \Orb_{\mathsf{H}}(g,\bar f_G)=\int_D i_g^*\mathcal R'.
\]

To check the Schwartz property, choose a real basis $X_1,\ldots,X_{2n-2}$ of $T_oD$ satisfying
\[
 \omega(X_1,\ldots,X_{2n-2})=1.
\]
For fixed $A_1,\ldots,A_m\in\mathfrak u(V)$, put $c(t)=\exp(t_1A_1)\cdots\exp(t_mA_m)$. By diagonal invariance,
\[
 \bar f_G(gc(t))=\mathcal R'_{(g^{-1}o,c(t)o)}\bigl(((g^{-1})_*X_j,c(t)_*X_j)_{j=1}^{2n-2}\bigr).
\]
The first-factor data are independent of $t$ and the vectors there have fixed norms; the second-factor data are independent of $g$. Differentiation at $t=0$ and diagonal invariance of the product metric therefore give, for every left-invariant differential operator $D$ of order $m$,
\[
 |D\bar f_G(g)|\le C_D\sum_{j=0}^m\|\nabla^j \mathcal R'(o,go)\|.
\]
By the Cartan decomposition, in the orthonormal basis fixed at $o$ one has $1+\|g\|+\|g^{-1}\|\asymp (1+q_\Delta(o,go))^{1/2}$. Every algebraic differential operator is a sum of left-invariant operators with regular-function coefficients, which grow polynomially in this group height. Hence the decay of $\mathcal R'$ implies that $\bar f_G$ is Schwartz by \cite[Corollary~4.1.3]{AGNash}. If $G$ has bounded-displacement support, so does $\mathcal R'$, and the Cartan decomposition gives compact support of $\bar f_G$.
\end{proof}

\begin{proof}[Completion of the proof of \Cref{thm:geometric}]
Let $f_0$ be the function constructed for $G_\Delta$ in \Cref{subsec:geometry-orbital}, and let $\bar f_G$ be as in \Cref{prop:green-independence}. On $\mathcal X_{\pi,\mathrm{sa}}$ put
\[
 f_0^G(M)=f_0(M)+\vartheta(M)\bar f_G(e^{-iM}),
\]
with extension by zero outside the chart. On the invariant support of $\vartheta$, \Cref{prop:fc}(iv) gives polynomial bounds for the derivatives of the exponential and for the inverse logarithm, in particular $1+\|M\|\le C(1+\|e^{-iM}\|+\|e^{iM}\|)^n$. The chain rule, the Schwartz property of $\bar f_G$ in group height, and the polynomial invariant map therefore show that the added term is Schwartz; the support of $\vartheta$ is compact in the space of invariants of the chart, so its extension is smooth. It has the required invariant support. Equivariance of the exponential and \Cref{prop:green-independence} give
\[
 \int_{\mathsf H}f_0^G(h^{-1}Mh)\,dh
 =\vartheta(M)\bigl(H(e^{-iM},G)-P(M)\bigr).
\]
This proves the theorem for arbitrary $G$.
\end{proof}

\section{Analytic comparison of Green periods and orbital derivatives}
\label{sec:analytic}

From this section onwards, we assume $n=2$.

In this section, we prove the identity $P=4S_2$, where $S_2$ is defined in \Cref{subsec:gaussian-derivative} in terms of the derivative of the orbital integral of the Gaussian function of Mihatsch, Sankaran and Yang. In \Cref{subsec:star-product}, we express $P$ in terms of the star product of two Green functions. We compute $P$ and $S_2$ separately in \Cref{subsec:radial-green,subsec:tail-reduction} and compare the resulting integrals in \Cref{subsec:comparison}.

\subsection{Orbital integrals of the Gaussian function}\label{subsec:gaussian-derivative}
With respect to the standard decomposition $\R^3=\R^2\oplus\R e$, write
\[
 Y=\begin{pmatrix}A_0+tI&v\\w&d\end{pmatrix},\qquad \tr A_0=0.
\]
The invariants are $t,d$ and
\[
 \alpha=\det A_0,\qquad \beta=wv,\qquad \tau=wA_0v.
\]
Put $\Delta=\tau^2+\alpha\beta^2$. Since $A_0^2=-\alpha I$, we have
\[
 \det\binom{w}{wA_0}\det[v,A_0v]=-\Delta.
\]
Thus regular semisimplicity is equivalent to $\Delta\ne0$. Put
\[
 Q=\tr Y^2=2t^2+d^2-2\alpha+2\beta.
\]
Recall the block decomposition of \Cref{subsec:incidence-period}:
\[
 M=\begin{pmatrix}B&u\\u^*&d\end{pmatrix},\qquad B=B_0+tI,\qquad \tr B_0=0.
\]
For matching $Y$ and $M$, the linear invariants above are given on the unitary side by
\[
 \alpha=\det B_0,\qquad \beta=\langle u,u\rangle,\qquad
 \tau=\langle u,B_0u\rangle,\qquad Q=\tr M^2.
\]
The Gram matrix of $u,B_0u$ has entries $\beta,\tau,\tau,-\alpha\beta$, and determinant $-\Delta$. For regular semisimple data these vectors form a basis of $W$. Thus the signature of the matching two-dimensional hermitian space is $(1,1)$ if $\Delta>0$, $(2,0)$ if $\Delta<0$ and $\beta>0$, and $(0,2)$ if $\Delta<0$ and $\beta<0$.

In this section $W$ has signature $(1,1)$, so matching regular semisimple data have $\Delta>0$.
On $\mathrm{GL}_2(\R)$ use the Iwasawa decomposition
\[
 h=\operatorname{diag}(h_1,h_2)n(y)k,\qquad n(y)=\begin{pmatrix}1&y\\0&1\end{pmatrix},\qquad h_1,h_2>0,\quad k\in O(2),
\]
with Haar measure
\[
 dh=\frac{dh_1}{h_1}\frac{dh_2}{h_2}\,dy\,dk,\qquad \operatorname{vol}(O(2))=1.
\]
For this real subgroup the complex and real determinant weights are related by $|\det h|_{\C}^s=|\det h|_{\R}^{2s}$.

On the linear side, write $\|\cdot\|_F$ for the Frobenius norm of matrices in the standard basis and $|\cdot|$ for the Euclidean norm of vectors. For $p=v+w^\op$ define the polynomial and Gaussian (the polynomial in \cite[Example~4.17]{MSY}) by
\[
 \mathcal P_2=\frac1{\sqrt2}\det[(A_0+A_0^\op)p,p],\qquad
 \Phi=\mathcal P_2 e^{-2\pi(\tr A_0A_0^\op+|v|^2+|w|^2+2t^2+d^2)}.
\]
Put
\[
 I(s,Y)=\int_{\mathrm{GL}_2(\R)}\Phi(h^{-1}Yh)\sgn\det h\,|\det h|_{\R}^s\,dh.
\]
As usual for Jacquet--Rallis orbital integrals, $I(s,Y)$ is smooth in $Y$ on the regular semisimple locus and entire in $s$ (cf. \cite[\S6.3.2]{CZ} and \cite[Proposition~5.2]{Lu}). Indeed, the cyclic matrices $[v,A_0v]$ and $\binom{w}{wA_0}$ are invertible and transform under $Y\mapsto h^{-1}Yh$ by left multiplication by $h^{-1}$ and right multiplication by $h$, respectively. This gives the locally uniform estimate
\[
 \|h\|_F+\|h^{-1}\|_F\ll(1+\|h^{-1}Yh\|_F)^2.
\]
Together with the rapid decay of the Schwartz function and polynomial volume growth of group-height balls, this justifies differentiation under the integral, locally uniformly in $Y$ and $s$.

For $Y$ matching a self-adjoint endomorphism of $V$, choose a representative with $\det[A_0v,v]>0$ and put
\[
 S_2(Y)=-e^{2\pi Q}I'(0,Y).
\]
By \cite[Theorem~4.15]{MSY}, $I(0,Y)=0$ on the matching orbits of signature $(1,1)$. For $r\in\mathrm{GL}_2(\R)$, a change of variables gives
\[
 I(s,r^{-1}Yr)=\sgn\det r\,|\det r|_{\R}^{-s}I(s,Y).
\]
Two representatives satisfying $\det[A_0v,v]>0$ differ by conjugation by an element of positive determinant. Differentiating the identity at $s=0$ and using $I(0,Y)=0$ shows that $S_2(Y)$ is independent of this choice. We also prove this vanishing directly in \Cref{subsec:identification}.

\begin{theorem}\label{thm:analytic}
For matching regular semisimple $Y$ and self-adjoint $M$,
\[
 P(M)=4S_2(Y).
\]
\end{theorem}
We prove the theorem in \Crefrange{subsec:star-product}{subsec:identification}, by reducing $P$ and $S_2$ separately and comparing the two integrals in \Cref{subsec:comparison}.

Both sides are independent of the scalar parameters $t,d$. Indeed, these parameters multiply the Gaussian by $e^{-2\pi(2t^2+d^2)}$, which is canceled by the same addition to $Q$ in the definition of $S_2$. On the unitary side, the section $s_2$ is unchanged by adding a scalar to $B_0$, and neither incidence section depends on $d$. Thus we may work with the reduced data $t=d=0$.

\subsection{Star product of Green functions}\label{subsec:star-product}
Recall from \Cref{subsec:incidence-period} that the incidence section decomposes as
\[
 s_1(M,\ell)=u^*|_\ell,\qquad s_2(M,\ell)=B|_\ell\bmod\ell=B_0|_\ell\bmod\ell,\qquad q_i=\|s_i\|^2.
\]
Both incidence bundles are line bundles when $n=2$.

Choose an orthonormal basis $(e_0,e_1)$ of $W$ with squared norms $-1,1$, and write $\ell=\C(e_0+\zeta e_1)$. Let $z_1,z_2$ be the holomorphic functions representing $s_1,s_2$ in the trivializations given by
\[
 s_1(M,\ell)(e_0+\zeta e_1)=z_1 e,\qquad
 s_2(M,\ell)(e_0+\zeta e_1)=z_2(e_1\bmod\ell),
\]
where we view $s_1(M,\ell)$ as a map to $\C e$. Let $h_i$ be the squared norms of the corresponding local frames, so that $q_i=h_i|z_i|^2$.

In the chosen basis, write $B=(B_{ij})_{0\le i,j\le1}$ and $u^*=((u^*)_0,(u^*)_1)$. We call the basis $(e_0,e_1)$ \emph{adapted to $u$} if $u\in\C e_0\cup\C e_1$. Such a basis exists if and only if $\beta\ne0$. In this case, put $b=|\beta|$ and $\epsilon=\sgn\beta$.

\begin{lemma}\label{lem:incidence-norms}
We have
\[
 \begin{gathered}
 z_1=(u^*)_0+(u^*)_1\zeta,\qquad z_2=B_{10}+(B_{11}-B_{00})\zeta-B_{01}\zeta^2,\\
 h_1=(1-|\zeta|^2)^{-1},\quad h_2=(1-|\zeta|^2)^{-2}.
 \end{gathered}
\]
If the basis is adapted to $u$, then
\begin{equation}\label{eq:q1-radial}
 q_1=\frac{b}{1-|\zeta|^2}\begin{cases}|\zeta|^2&\epsilon=1,\\1&\epsilon=-1.\end{cases}
\end{equation}
\end{lemma}
\begin{proof}
The formula for $z_1$ follows from the definition of $s_1$, and the formula for $z_2$ follows from the definition of $s_2$ and the identity $e_0=-\zeta e_1\bmod\ell$. The generator $e_0+\zeta e_1$ has positive norm squared $1-|\zeta|^2$ in the metric on the negative tautological line. The class of $e_1$ generates $W/\ell$ and has squared norm $(1-|\zeta|^2)^{-1}$, as is seen by orthogonal projection to $\ell^\perp$. Dividing the squared norms of $e$ and of the class of $e_1$ by that of the tautological generator gives the formulas for $h_1,h_2$.

In an adapted basis, $u$ is a multiple of $e_1$ for $\epsilon=1$ and of $e_0$ for $\epsilon=-1$, with coefficient of absolute value $\sqrt b$. Substitution gives \eqref{eq:q1-radial}.
\end{proof}

By \Cref{lem:incidence-nonvanishing}(i), we have $u\ne0$ and $B$ is not scalar. By \Cref{lem:incidence-norms}, $z_1$ and $z_2$ are nonzero polynomials of degrees at most one and two, respectively. Let $Z_i$ be the zero divisor of $s_i$. Both divisors have finite support.

Put $\kappa=8\pi$ and $E_1(x)=\int_x^\infty e^{-r}\,dr/r$. Set
\[
 G_i=E_1(\kappa q_i),\qquad i=1,2.
\]
These are the Green functions of Kudla type associated with the line bundle sections $2s_i$ \cite{Kudla}; see \cite[Example~2.6.3]{GS}.
For fixed $M$, put
\[
 A_i=\frac{i}{2\pi q_i}\partial q_i\wedge\bar\partial q_i,\qquad C_i=\ddc\log h_i.
\]
For $\upsilon>0$, define
\[
 a_i(\upsilon)=e^{-\kappa\upsilon q_i},\qquad
 \Omega_i(\upsilon)=a_i(\upsilon)(\kappa\upsilon A_i-C_i).
\]
\begin{lemma}\label{lem:line-trans}
The forms $A_i$ and $\Omega_i(\upsilon)$ extend smoothly across $Z_i$. Moreover,
\begin{equation}\label{eq:line-trans}
 \Omega_i(\upsilon)=\ddc E_1(\kappa\upsilon q_i)+[Z_i],\qquad
 \upsilon\partial_\upsilon\Omega_i(\upsilon)=-\ddc a_i(\upsilon).
\end{equation}
\end{lemma}
\begin{proof}
Since $q_i=h_i|z_i|^2$, we have
\[
 A_i=\frac{ih_i}{2\pi}(dz_i+z_i\partial\log h_i)\wedge(d\bar z_i+\bar z_i\bar\partial\log h_i),
\]
which establishes smoothness of both forms. Away from $Z_i$ we have $\ddc\log q_i=C_i$ and $\ddc q_i=A_i+q_iC_i$. Using $E_1'(x)=-e^{-x}/x$, direct differentiation gives
\[
 \ddc E_1(\kappa\upsilon q_i)=a_i(\upsilon)(\kappa\upsilon A_i-C_i).
\]
Since $E_1(\kappa\upsilon q_i)+\log q_i$ is smooth across $Z_i$, the first identity follows from the Poincar\'e--Lelong formula. Differentiating it in $\upsilon$ gives the second identity.
\end{proof}
Put $\Omega_i=\Omega_i(1)=\ddc G_i+[Z_i]$. The following proposition identifies the period of the incidence Green current $\mathfrak A_M$ defined in \Cref{subsec:incidence-period} with that of the star product.
\begin{proposition}\label{lem:ordered}
For every regular semisimple self-adjoint $M$,
\begin{equation}\label{eq:P}
 P(M)=\int_D(G_2\Omega_1+[Z_2]G_1).
\end{equation}
\end{proposition}
\begin{proof}
We adapt the proof of Garc\'ia--Sankaran's star product formula \cite[Theorem~2.7.1]{GS}, taking care of the boundary contribution at infinity.

\smallskip
\noindent\textit{(1) Comparison of Green forms on $D^\circ:=D\setminus(Z_1\cup Z_2)$.}
For the two line bundle summands $F_i$ of $E_{\mathrm{inc}}$, write $w_i=2\sqrt{\upsilon}s_i$. By the scalar degree-zero term in \Cref{prop:superconnection}(i), we have $\nu^o(F_i,w_i)_{[0]}=a_i(\upsilon)$ and $\varphi^o(F_i,w_i)_{[0]}=0$. The normalized degree-two component $(i/2\pi)\varphi^o(F_i,w_i)_{[2]}$ equals $\Omega_i(\upsilon)$: integrate the transgression identity in \Cref{prop:superconnection}(ii) from $\upsilon$ to infinity off $Z_i$, using the decay in (i) and \eqref{eq:line-trans}, then extend by smoothness. Thus \Cref{prop:superconnection}(iv) gives
\[
 \Psi_M(\upsilon)=a_2(\upsilon)\Omega_1(\upsilon)+a_1(\upsilon)\Omega_2(\upsilon).
\]

Consider the one-form in the variables $(\upsilon_1,\upsilon_2)$ with values in differential two-forms on $D^\circ$
\[
 \varpi=a_2(\upsilon_2)\Omega_1(\upsilon_1)\,d\log\upsilon_2
 +a_1(\upsilon_1)\Omega_2(\upsilon_2)\,d\log\upsilon_1.
\]
Let $\gamma_{\mathrm{diag}}$ be the diagonal path from $(1,1)$ to $(T_{\max},T_{\max})$, and let $\gamma_{\mathrm{ord}}$ be the path from $(1,1)$ to $(1,T_{\max})$ and then to $(T_{\max},T_{\max})$. Their integrals are
\[
 \begin{aligned}
 \int_{\gamma_{\mathrm{diag}}}\varpi
 &=\int_1^{T_{\max}}\Psi_M(\upsilon)\frac{d\upsilon}{\upsilon},\\
 \int_{\gamma_{\mathrm{ord}}}\varpi
 &=\Omega_1(1)\int_1^{T_{\max}}a_2(\upsilon_2)\frac{d\upsilon_2}{\upsilon_2}
 +\Omega_2(T_{\max})\int_1^{T_{\max}}a_1(\upsilon_1)\frac{d\upsilon_1}{\upsilon_1}.
 \end{aligned}
\]
On $D^\circ$, both $q_i$ are positive, so the exponential factors ensure locally uniform convergence of these integrals, together with all derivatives in the disc coordinate. As $T_{\max}\to\infty$, we have
\[
 \int_{\gamma_{\mathrm{diag}}}\varpi\longrightarrow\mathfrak A_M,\qquad
 \int_{\gamma_{\mathrm{ord}}}\varpi\longrightarrow G_2\Omega_1,
\]
since $\Omega_2(T_{\max})\to0$ and the integral of $a_1$ stays bounded.

Write $d_\upsilon$ for exterior differentiation in $(\upsilon_1,\upsilon_2)$, reserving $d,\partial,\bar\partial$ for differentiation on $D^\circ$. For this calculation write $a_i=a_i(\upsilon_i)$ and $\Omega_i=\Omega_i(\upsilon_i)$. By \eqref{eq:line-trans},
\[
 \begin{aligned}
 d_\upsilon\varpi
 &=\left(a_2\upsilon_1\frac{\partial\Omega_1}{\partial\upsilon_1}
 -a_1\upsilon_2\frac{\partial\Omega_2}{\partial\upsilon_2}\right)
 d\log\upsilon_1\wedge d\log\upsilon_2\\
 &=-(a_2\ddc a_1-a_1\ddc a_2)\,
 d\log\upsilon_1\wedge d\log\upsilon_2.
 \end{aligned}
\]
Let
\[
 \mathcal T=\{(\upsilon_1,\upsilon_2):1\le\upsilon_1\le\upsilon_2\le T_{\max}\},
\]
oriented by $d\upsilon_1\wedge d\upsilon_2$. The path $\gamma_{\mathrm{ord}}-\gamma_{\mathrm{diag}}$ is the negatively oriented boundary of $\mathcal T$. Applying Stokes' formula in the variables $(\upsilon_1,\upsilon_2)$, with the point of $D^\circ$ fixed, we obtain
\[
 \int_{\gamma_{\mathrm{ord}}}\varpi-\int_{\gamma_{\mathrm{diag}}}\varpi
 =-\int_{\mathcal T}d_\upsilon\varpi.
\]
Substituting the formula for $d_\upsilon\varpi$ gives
\[
 \begin{aligned}
 &\int_{\gamma_{\mathrm{ord}}}\varpi-\int_{\gamma_{\mathrm{diag}}}\varpi\\
 &\quad=\int_1^{T_{\max}}\int_{\upsilon_1}^{T_{\max}}
 (a_2\ddc a_1-a_1\ddc a_2)
 \frac{d\upsilon_2}{\upsilon_2}\frac{d\upsilon_1}{\upsilon_1}\\
 &\quad=\frac{i}{2\pi}d\int_1^{T_{\max}}\int_{\upsilon_1}^{T_{\max}}
 (a_2\bar\partial a_1+a_1\partial a_2)
 \frac{d\upsilon_2}{\upsilon_2}\frac{d\upsilon_1}{\upsilon_1},
 \end{aligned}
\]
where the last equality follows from the product rule and the fact that $D$ has complex dimension one. On compact subsets of $D^\circ$, the exponential factors also justify taking the limit in the double integral and commuting it with $d$.
Letting $T_{\max}\to\infty$ and using $a_i(\upsilon_i)=e^{-\kappa\upsilon_i q_i}$, we obtain, by integrating first in $\upsilon_2$,
\[
 \begin{aligned}
 &\int_1^\infty\int_{\upsilon_1}^\infty
 a_1\partial a_2\frac{d\upsilon_2}{\upsilon_2}\frac{d\upsilon_1}{\upsilon_1}\\
 &\quad=-\int_1^\infty e^{-\kappa\upsilon_1 q}
 \frac{d\upsilon_1}{\upsilon_1}\,\partial\log q_2\\
 &\quad=-E_1(\kappa q)\,\partial\log q_2.
 \end{aligned}
\]
Reversing the order of integration for the other term gives
\[
 \begin{aligned}
 &\int_1^\infty\int_{\upsilon_1}^\infty
 a_2\bar\partial a_1\frac{d\upsilon_2}{\upsilon_2}\frac{d\upsilon_1}{\upsilon_1}\\
 &\quad=\int_1^\infty\int_1^{\upsilon_2}
 a_2\bar\partial a_1\frac{d\upsilon_1}{\upsilon_1}\frac{d\upsilon_2}{\upsilon_2}\\
 &\quad=-\int_1^\infty e^{-\kappa\upsilon_2 q_2}
 (e^{-\kappa q_1}-e^{-\kappa\upsilon_2 q_1})
 \frac{d\upsilon_2}{\upsilon_2}\,\bar\partial\log q_1\\
 &\quad=-(e^{-\kappa q_1}G_2-E_1(\kappa q))\,\bar\partial\log q_1.
 \end{aligned}
\]
Thus on $D^\circ$,
\begin{equation}\label{eq:star-primitive}
 G_2\Omega_1-\mathfrak A_M=d\eta,
\end{equation}
where
\[
 \eta=-\frac{i}{2\pi}\left(E_1(\kappa q)\,\partial\log q_2
 +(e^{-\kappa q_1}G_2-E_1(\kappa q))\,\bar\partial\log q_1\right).
\]

\smallskip
\noindent\textit{(2) Application of Stokes' formula on $D$.}
To integrate \eqref{eq:star-primitive} over $D$, choose $R<1$ such that the compact subdisc $D_R=\{|\zeta|\le R\}$ contains all the zeros of $s_1$ and $s_2$ in its interior. For sufficiently small $\varepsilon>0$, let
\[
 D_{R,\varepsilon}=D_R\setminus\bigcup_{p\in |Z_1|\cup |Z_2|}B(p,\varepsilon),
\]
where $B(p,\varepsilon)$ is the open disc of radius $\varepsilon$ centered at $p$ in the coordinate $\zeta$, and these discs are pairwise disjoint and contained in the interior of $D_R$. By Stokes' formula,
\begin{equation}\label{eq:star-boundary}
 \int_{D_{R,\varepsilon}}(G_2\Omega_1-\mathfrak A_M)
 =\int_{\partial D_R}\eta
 -\sum_{p\in |Z_1|\cup |Z_2|}\int_{\partial B(p,\varepsilon)}\eta,
\end{equation}
where all circles on the right-hand side are positively oriented. In Steps (3) and (4), we evaluate the boundary contributions at the zeros and at infinity, respectively.

\smallskip
\noindent\textit{(3) Boundary contributions at the zeros.}
The zero loci $Z_1$ and $Z_2$ are disjoint by \Cref{lem:incidence-nonvanishing}(ii). For $p\in |Z_2|$, let $m_p$ be its multiplicity in $Z_2$. In the local coordinate $z=\zeta-\zeta(p)$ centered at $p$, write $q_2=h|z|^{2m_p}$ with $h$ smooth and positive. Since $q_1(p)>0$, the first term in $\eta$ has singular part $-\frac{i}{2\pi}m_pG_1(p)\,dz/z$ with bounded remainder, while the second is $O(1+|\log|z||)$ in the local coordinate. Consequently,
\[
 \lim_{\varepsilon\to0}\int_{\partial B(p,\varepsilon)}\eta=m_pG_1(p).
\]
Near a zero of $s_1$, the function $e^{-\kappa q_1}G_2-E_1(\kappa q)$ is smooth and divisible by $q_1$, since $q_2>0$ there. Its product with $\bar\partial\log q_1$ therefore extends smoothly, as does the first term of $\eta$. Hence, for $p\in |Z_1|$,
\[
 \lim_{\varepsilon\to0}\int_{\partial B(p,\varepsilon)}\eta=0.
\]
Summing over the zeros, we obtain
\[
 \lim_{\varepsilon\to0}\sum_{p\in |Z_1|\cup |Z_2|}\int_{\partial B(p,\varepsilon)}\eta
 =\sum_{p\in |Z_2|}m_pG_1(p)=\int_{Z_2}G_1.
\]

\smallskip
\noindent\textit{(4) Boundary contribution at infinity.}
Outside a compact subdisc containing the zeros of $s_1$ and $s_2$, the inverses $q_i^{-1}$ and the coordinate coefficients of $\partial\log q_i$, $\bar\partial\log q_i$ have at most polynomial growth in $\operatorname{ht}_D(\zeta)$, by factoring the polynomials representing $s_i$ and using the formulas for the metrics. The same is true of the coefficients of $A_i,C_i$. The inequality $E_1(x)\le e^{-x}/x$ gives
\[
 e^{-\kappa q_1}G_2\le\frac{e^{-\kappa q}}{\kappa q_2},\qquad
 E_1(\kappa q)\le\frac{e^{-\kappa q}}{\kappa q}.
\]
The coordinate coefficients of $\eta$ and $G_2\Omega_1$ are therefore bounded by a polynomial in the disc height times $e^{-\kappa q}$. The disc height is bounded by a polynomial in $1+N$ by \Cref{lem:proper}, and $4q=N^2-Q$ by \eqref{eq:normid}. These bounds imply rapid decay in the disc height. In particular, $G_2\Omega_1$ is integrable at infinity, and
\[
 \lim_{R\to1}\int_{\partial D_R}\eta=0.
\]
Moreover, $G_2\Omega_1$ is locally integrable at the zeros by its logarithmic singularity at $Z_2$, and $\mathfrak A_M$ is integrable by \Cref{cor:P-converges}. Taking first $\varepsilon\to0$ and then $R\to1$ in \eqref{eq:star-boundary}, we obtain
\[
 \int_D G_2\Omega_1-P(M)=-\int_{Z_2}G_1.
\]
This is \eqref{eq:P}.
\end{proof}

\subsection{Computation of \texorpdfstring{$P$}{P}}\label{subsec:radial-green}
We first assume $\beta\ne0$. The case $\beta=0$ will follow by continuity. Choose an adapted basis of $W$. By \Cref{lem:incidence-norms}, $q_1$ is radial in the corresponding disc coordinate, and hence so is $\Omega_1$.

By \Cref{lem:incidence-nonvanishing}(i), $u$ is cyclic for $B$. Since $B$ is self-adjoint, $B_{01}=-\overline{B_{10}}$; if either off-diagonal entry vanished, $B$ would be diagonal in this basis, contrary to cyclicity. The formula for $z_2$ in \Cref{lem:incidence-norms} thus gives $z_2(0)=B_{10}\ne0$. We absorb the divisor term in \eqref{eq:P} into the Green function $G_2$ by putting
\begin{equation}\label{eq:corrected}
 \widetilde G_2=G_2+\log\left|\frac{z_2(\zeta)}{z_2(0)}\right|^2.
\end{equation}

\begin{lemma}\label{lem:green-stokes}
The function $\widetilde G_2$ is smooth, $\ddc\widetilde G_2=\Omega_2$, and $\widetilde G_2|_{Z_1}=G_2|_{Z_1}$. Moreover,
\[
 P=\int_D\widetilde G_2\Omega_1.
\]
\end{lemma}
\begin{proof}
By \eqref{eq:q1-radial}, $Z_1=\{0\}$ if $\beta>0$ and $Z_1=\varnothing$ if $\beta<0$. Put $f=\log|z_2(\zeta)/z_2(0)|^2$. By the Poincar\'e--Lelong formula, $\ddc f=[Z_2]$. Since $E_1(t)+\log t$ is smooth at zero, $\widetilde G_2$ is smooth and $\ddc\widetilde G_2=\Omega_2$. Moreover, $f|_{Z_1}=0$, so $\widetilde G_2|_{Z_1}=G_2|_{Z_1}$.

Using Stokes and the disjointness of $Z_1$ and $Z_2$, we have
\[
 \int_D f\Omega_1=\int_D f\ddc G_1+\int_{Z_1} f
 =\int_D G_1\ddc f=\int_{Z_2}G_1.
\]
To justify Stokes, insert compactly supported radial cutoffs tending to one. Near the boundary, $q_1\gg(1-|\zeta|^2)^{-1}$, so $G_1$ and its derivatives decrease faster than any power of the disc height. The function $f$ and its derivatives have at most polynomial growth in the disc height outside a compact subdisc containing the zeros of $z_2$, by factoring $z_2$. Hence the cutoff errors tend to zero. The distributional identities are valid at the interior zeros since each function is smooth near the singularities of the other. The assertion now follows from \eqref{eq:P}:
\[
 P=\int_D G_2\Omega_1+\int_{Z_2}G_1=\int_D\widetilde G_2\Omega_1.
\]
\end{proof}

Put $\lambda=4\pi b$ and write $\zeta=|\zeta|e^{i\phi}$, $x=(1+|\zeta|^2)/(1-|\zeta|^2)$. The displayed formula for the first section gives $q_1=\frac b2(x-\epsilon)$. Differentiating the formula for $q_1$ in \eqref{eq:q1-radial}, we obtain
\[
 A_1=\frac{b(x+\epsilon)}{2\pi}\omega,\qquad C_1=\frac{\omega}{\pi}.
\]
Since $\omega=\frac14 dx\,d\phi$, equation \eqref{eq:line-trans} at scale one gives
\[
 \Omega_1=\frac{\lambda(x+\epsilon)-1}{\pi}e^{-\lambda(x-\epsilon)}\omega
 =w_\epsilon(x)\,dx\,\frac{d\phi}{2\pi},
\]
where
\[
 w_\epsilon(x)=\frac{\lambda(x+\epsilon)-1}{2}e^{-\lambda(x-\epsilon)}.
\]

Since $\Omega_1$ is radial, we obtain
\begin{equation}\label{eq:radial-green}
 P=\int_1^\infty w_\epsilon(x)\int_0^{2\pi}\widetilde G_2\,\frac{d\phi}{2\pi}\,dx.
\end{equation}

\subsection{Computation of \texorpdfstring{$S_2$}{S2}}\label{subsec:tail-reduction}
We now compute $S_2$ for the reduced linear data $Y=(A_0,v,w)$ with $\beta\ne0$. Put $a=\tau/\beta$ and $L=\sqrt\Delta/b$.
Choose the matching linear orbit representative
\[
A_0=\begin{pmatrix}a&L\\-L&-a\end{pmatrix},\qquad
v=\sqrt b\binom{1}{0},\qquad w=\epsilon\sqrt b\,(1,0).
\]
Since $\mathcal P_2(k^{-1}Yk)=\det(k)\mathcal P_2(Y)$ for $k\in O(2)$, the signed Gaussian integrand is right $O(2)$-invariant.
For positive triangular representatives $h=\operatorname{diag}(h_1,h_2)n(y)$ in $X_2=\mathrm{GL}_2(\R)^+/\mathrm{SO}(2)$, put $c=\sqrt{1+y^2}$ and use Iwasawa coordinates $(r,s,y)$ defined by
\[
 e^r=c\frac{h_1}{h_2},\qquad
 e^s=ch_1^2.
\]
With $\operatorname{vol}O(2)=1$, the logarithmic determinant and Haar measure become
\[
 \Lambda_h=\log|\det h|=s-r,\qquad
 d\log h_1\,d\log h_2\,dy=\tfrac12\,dr\,ds\,dy.
\]
The coordinate $s$ is unrelated to the complex parameter of $I(s,Y)$. Put $x=c\cosh s$, $g_0=e^{-\lambda(x-\epsilon)}$, and
\[
 U=ay+Lc\cosh r,\qquad D_{\mathrm{Iw}}=\epsilon+\frac{\cosh s}{c}.
\]
\begin{lemma}\label{lem:iw-gaussian}
For the reduced linear representative and Iwasawa coordinates above,
\[
 e^{2\pi Q}e^{-2\pi\|h^{-1}Yh\|_F^2}=g_0e^{-\kappa U^2}
\]
and
\begin{equation}\label{eq:poly}
 \mathcal P_2(h^{-1}Yh)=2\sqrt2\,b\left[yc\,U_y\sinh s+D_{\mathrm{Iw}}U_r\right].
\end{equation}
Here $U_y$ is taken with $r$ fixed, so
\[
 U_y=a+\frac{Ly}{c}\cosh r,\qquad U_r=Lc\sinh r.
\]
\end{lemma}
\begin{proof}
Put $T=h_1/h_2$. The transformed block, column and row are
\[
 A'=\begin{pmatrix}a+LTy&2ay+L/T+LTy^2\\-LT&-a-LTy\end{pmatrix},\quad
 v'=\sqrt b\,h_1^{-1}\binom{1}{0},\quad w'=\epsilon\sqrt b\,h_1(1,y).
\]
Since $e^r=cT$, we have $A'_{12}-A'_{21}=2U$. Also $e^s=ch_1^2$ gives
\[
 |v'-(w')^\op|^2=b(h_1^{-2}+c^2h_1^2-2\epsilon)=2b(x-\epsilon).
\]
Consequently $\|h^{-1}Yh\|_F^2-Q=4U^2+2b(x-\epsilon)$, proving the first formula. For the polynomial, put $p_1=h_1^{-1}+\epsilon h_1$, $p_2=\epsilon h_1 y$, and $D'=2ay+L/T+LT(y^2-1)$. Expanding the determinant gives
\[
 \frac{\mathcal P_2(h^{-1}Yh)}{2\sqrt2\,b}
 =(a+LTy)p_1p_2+\frac{D'}4(p_2^2-p_1^2).
\]
Substitution of $T=e^r/c$ and $h_1^2=e^s/c$ gives $yc\sinh s\,U_y+D_{\mathrm{Iw}}U_r$, proving \eqref{eq:poly}.
\end{proof}
The corresponding oriented Gaussian density is the three-form
\[
\psi_Y
=\frac12\mathcal P_2(h^{-1}Yh)e^{-\kappa U^2}g_0
\,dr\wedge ds\wedge dy.
\]
Then
\[
 S_2=-\int_{X_2}\Lambda_h\,\psi_Y.
\]

The Mathai--Quillen construction of the Gaussian function in \cite{MSY} and the associated transgression formula \cite[Propositions~4.5 and~4.12]{MSY} suggest computing the orbital derivative using Stokes' formula. For any primitive $\Theta$ of $\psi_Y$ with sufficient decay, Stokes gives
\begin{equation}\label{eq:weighted-stokes}
 S_2=\int_{X_2}d\Lambda_h\wedge\Theta.
\end{equation}
The two summands of the polynomial \eqref{eq:poly} suggest the following explicit primitive of $\psi_Y$. Write $\erfc(t)=\frac{2}{\sqrt\pi}\int_t^\infty e^{-u^2}\,du$ for the complementary error function, and set
\[
 E=\erfc(\sqrt\kappa\,U).
\]
\begin{proposition}\label{lem:axial-primitive}
The two-form
\[
 \Theta_Y=-\frac b4\left[D_{\mathrm{Iw}}g_0E\,ds\wedge dy
 +\frac y\lambda g_0E_y\,dr\wedge dy\right]
\]
satisfies $d\Theta_Y=\psi_Y$. Its coefficients and their derivatives decrease rapidly in $(r,s,y)$, with sufficient decay for \eqref{eq:weighted-stokes}, Fubini, and integration by parts in $y$.
\end{proposition}
\begin{proof}
Since $E_j=-4\sqrt2\,e^{-\kappa U^2}U_j$ for $j=r,y$ and $\partial_sg_0=-\lambda c\sinh s\,g_0$, the density becomes
\[
 4\psi_Y=-b g_0\bigl[D_{\mathrm{Iw}}E_r+yc\sinh s\,E_y\bigr]\,dr\wedge ds\wedge dy.
\]
The factors $g_0$ and $D_{\mathrm{Iw}}$ are independent of $r$, while $E_y$ is independent of $s$. Thus the two summands are total derivatives in $r$ and $s$, respectively:
\[
 4\psi_Y=-b\left[\partial_r(D_{\mathrm{Iw}}g_0E)
 -\partial_s\left(\frac y\lambda g_0E_y\right)\right]dr\wedge ds\wedge dy.
\]
The displayed decomposition gives $d\Theta_Y=\psi_Y$. To check decay, note that the factor $g_0=e^{\lambda\epsilon}e^{-\lambda c\cosh s}$ controls large $|s|$ and $|y|$. For sufficiently large $|r|$, the inequality $U\ge c(L\cosh r-|a|)$ gives Gaussian decay of $E$ and its derivatives, uniformly in $y$. For bounded $r$, the remaining factors and their derivatives grow at most polynomially in $c$ and $\cosh s$, while $g_0$ decreases exponentially in $c\cosh s$. Together with the estimates for large $|r|$, this proves the asserted rapid decay of $\Theta_Y$ and justifies Stokes' formula, Fubini's theorem, and integration by parts in $y$.
\end{proof}

Taking $\Theta=\Theta_Y$ in \eqref{eq:weighted-stokes} and using $d\Lambda_h=ds-dr$ gives
\begin{equation}\label{eq:linear-tail}
 4S_2=b\int_{\R^3}g_0\left[D_{\mathrm{Iw}}E+\frac y\lambda E_y\right]dr\,ds\,dy.
\end{equation}

Integrating by parts in $y$, using $\partial_y g_0=-\lambda x_y g_0$ and
\[
 D_{\mathrm{Iw}}+yx_y=\epsilon+\frac{\cosh s}{c}+\frac{y^2\cosh s}{c}=\epsilon+x,
\]
we obtain
\[
 4S_2=b\int_{\R^3}g_0(x+\epsilon-\lambda^{-1})E\,dr\,ds\,dy.
\]
To identify the radial weights, put $\xi=c\sinh s$ and introduce polar coordinates $y=R\cos\theta$, $\xi=R\sin\theta$, where $R=\sqrt{x^2-1}$. Indeed, $x^2=1+y^2+\xi^2$ and $\partial_s\xi=x$, so $ds\,dy=dx\,d\theta$ as positive measures. Since $\lambda=4\pi b$, we obtain
\begin{equation}\label{eq:radial-linear}
 4S_2=\int_1^\infty w_\epsilon(x)\int_0^{2\pi}\int_{\R}\erfc\bigl(\sqrt\kappa(d_\theta+c_\theta\cosh r)\bigr)\,dr\,\frac{d\theta}{2\pi}\,dx,
\end{equation}
where $d_\theta=aR\cos\theta$ and $c_\theta=L\sqrt{1+R^2\cos^2\theta}$. In particular, $x$ is identified with the radial coordinate in \eqref{eq:radial-green}.

\subsection{Comparison of \texorpdfstring{$P$ and $4S_2$}{P and 4S2}}\label{subsec:comparison}
The radial integrals \eqref{eq:radial-green} and \eqref{eq:radial-linear} have the same weight. Thus, to prove $P=4S_2$, it suffices to establish the following identity relating the exponential integral and the complementary error function.

\begin{lemma}\label{lem:projection}
For each $x\ge1$,
\begin{equation}\label{eq:projection}
 \int_0^{2\pi}\widetilde G_2\,\frac{d\phi}{2\pi}
 =\int_0^{2\pi}\int_{\R}\erfc\bigl(\sqrt\kappa(d_\theta+c_\theta\cosh r)\bigr)\,dr\,\frac{d\theta}{2\pi}.
\end{equation}
\end{lemma}
\begin{proof}
We express $G_2$ in terms of a Gaussian logarithmic potential and use Jensen's formula to relate its angular integral to the Gaussian tails on the right hand side.

\smallskip
\noindent\textit{(1) Logarithmic potential representation of $G_2$.}
Recall that $G_2=E_1(\kappa q_2)$. By \eqref{eq:corrected},
\[
 \widetilde G_2=E_1(\kappa q_2)+\log q_2+2\log(1-|\zeta|^2)-\log|z_2(0)|^2.
\]
The last two terms are constant on each circle of fixed radius. We therefore compute the angular integral of $E_1(\kappa q_2)+\log q_2$.
Let $Z_{\C}$ and $Z_{\R}$ be Gaussian random variables with probability measures
\[
 \frac{\kappa}{\pi}e^{-\kappa|z|^2}\,d\Re z\,d\Im z,
 \qquad \sqrt{\frac{\kappa}{\pi}}e^{-\kappa t^2}\,dt,
\]
respectively. By Jensen's formula, for $r_0\ge0$ and $z\ne0$,
\[
 \int_0^{2\pi}\log|z-r_0 e^{i\theta}|^2\,\frac{d\theta}{2\pi}
 =\log\max(|z|^2,r_0^2).
\]
Using the defining integral of $E_1$ and conditioning on the radius of $Z_{\C}$, we obtain
\begin{align*}
 E_1(\kappa|z|^2)
 &=\int_{|z|^2}^\infty\Pr(|Z_{\C}|^2>t)\frac{dt}{t}\\
 &=\E\log\max(|z|^2,|Z_{\C}|^2)-\log|z|^2\\
 &=\E\log|z-Z_{\C}|^2-\log|z|^2.
\end{align*}
Thus $E_1(\kappa|z|^2)+\log|z|^2=\E\log|z-Z_{\C}|^2$, with continuous extension at zero.

\smallskip
\noindent\textit{(2) The double angular integral.}
To relate this logarithmic potential to the complementary error function, we use the elementary identity
\[
 \log|z|^2=2\log 2+\int_0^{2\pi}\log|\Re(e^{-i\theta}z)|^2\,\frac{d\theta}{2\pi}.
\]
By rotational invariance, $\Re(e^{-i\theta}Z_{\C})$ has the law of $Z_{\R}$. Consequently,
\[
 \E\log|z-Z_{\C}|^2=2\log 2+\int_0^{2\pi}\E\log|\Re(e^{-i\theta}z)-Z_{\R}|^2\,\frac{d\theta}{2\pi}.
\]
Writing $\rho=|\zeta|$ and choosing a continuous expression $q_2(\rho e^{-i\phi})=|z(\phi)|^2$ (made explicit in Step~(3)), we obtain
\begin{align*}
 &\int_0^{2\pi}\E\log|z(\phi)-Z_{\C}|^2\,\frac{d\phi}{2\pi}\\
 &\quad=2\log 2+\int_0^{2\pi}\left(\int_0^{2\pi}
 \E\log|\Re(e^{-i\theta}z(\phi))-Z_{\R}|^2\,\frac{d\phi}{2\pi}\right)\frac{d\theta}{2\pi}.
\end{align*}
The interchange is justified by absolute integrability of the logarithm against a Gaussian, uniformly for bounded centers. 

\smallskip
\noindent\textit{(3) Evaluation of the inner integral.}
By \Cref{lem:incidence-norms}, $q_2(\zeta)=|z_2(\zeta)|^2/(1-|\zeta|^2)^2$. Multiplying the basis vector orthogonal to $u$ by a scalar of absolute value one, we may take
\[
 B_0=\begin{pmatrix}-\epsilon a&-L\\ L&\epsilon a\end{pmatrix}.
\]
Indeed the diagonal entry corresponding to $u$ is $a$ and $\det B_0=\alpha=L^2-a^2$ determines the absolute value of the off-diagonal entry. This change of basis leaves the angular integral unchanged. We have $z_2(\zeta)=L(1+\zeta^2)+2\epsilon a\zeta$. Parametrize the circle by $\zeta=\rho e^{-i\phi}$, where $\rho=|\zeta|$; reversing the angle does not change the integral. Since $x=(1+\rho^2)/(1-\rho^2)$ and $R=2\rho/(1-\rho^2)$, we obtain
\[
 q_2(\zeta)=|z(\phi)|^2,
\]
where
\[
 z(\phi)=\frac{e^{i\phi}z_2(\rho e^{-i\phi})}{1-\rho^2}=\epsilon aR+Lx\cos\phi+iL\sin\phi.
\]
It follows that
\begin{align*}
 \Re(e^{-i\theta}z(\phi))
 &=\epsilon aR\cos\theta+Lx\cos\theta\cos\phi+L\sin\theta\sin\phi\\
 &=\epsilon d_\theta+c_\theta\cos(\phi-\phi_\theta)
\end{align*}
for some $\phi_\theta\in\R$, with $d_\theta,c_\theta$ as in \eqref{eq:radial-linear}.
Since translation in $\phi$ preserves the angular measure, the inner integral in Step~(2) is
\[
 \int_0^{2\pi}\E\log|\epsilon d_\theta+c_\theta\cos\phi-Z_{\R}|^2\,\frac{d\phi}{2\pi}.
\]
We evaluate this integral by Jensen's formula.
For real $t$ and $C>0$, Jensen's formula applied to $z^2+2(t/C)z+1$ gives
\[
 \int_0^{2\pi}\log|t+C\cos\phi|^2\,\frac{d\phi}{2\pi}
 =2\log(C/2)+2\int_0^\infty \mathbf 1_{\{|t|>C\cosh r\}}\,dr.
\]
Taking $t=d-Z_{\R}$ for real $d$ and taking expectations, Tonelli applies to the nonnegative excess. Since $2\Pr(Z_{\R}>v)=\erfc(\sqrt\kappa v)$, we obtain
\begin{align*}
 &\int_0^{2\pi}\E\log|d+C\cos\phi-Z_{\R}|^2\,\frac{d\phi}{2\pi}\\
 &\quad=2\log(C/2)+\int_0^\infty\bigl[\erfc(\sqrt\kappa(C\cosh r-d))
 +\erfc(\sqrt\kappa(C\cosh r+d))\bigr]dr.
\end{align*}
Applying this identity with $d=\epsilon d_\theta$ and $C=c_\theta$ evaluates the inner integral. After integration in $\theta$ the two tails have equal integrals, by $\theta\mapsto\theta+\pi$. Using evenness in $r$, we conclude that
\begin{align*}
 &\int_0^{2\pi}\E\log|z(\phi)-Z_{\C}|^2\,\frac{d\phi}{2\pi}\\
 &\quad=\int_0^{2\pi}\log c_\theta^2\,\frac{d\theta}{2\pi}
 +\int_0^{2\pi}\int_{\R}\erfc\bigl(\sqrt\kappa(d_\theta+c_\theta\cosh r)\bigr)\,dr\,\frac{d\theta}{2\pi}.
\end{align*}

\smallskip
\noindent\textit{(4) Normalization and conclusion.}
Using Step~(1), together with $|z_2(0)|=L$ from Step~(3) and $1-|\zeta|^2=2/(x+1)$, we get
\[
 \int_0^{2\pi}\widetilde G_2\,\frac{d\phi}{2\pi}
 =\int_0^{2\pi}\E\log|z(\phi)-Z_{\C}|^2\,\frac{d\phi}{2\pi}-\log L^2-2\log\frac{x+1}{2}.
\]
By Jensen's formula,
\[
 \int_0^{2\pi}\log c_\theta^2\,\frac{d\theta}{2\pi}=\log L^2+2\log\frac{x+1}{2},
\]
as follows from
\[
 1+R^2\cos^2\theta=\left|\frac{x+1}{2}+\frac{x-1}{2}e^{2i\theta}\right|^2.
\]
This proves \eqref{eq:projection}.
\end{proof}
Combining \eqref{eq:radial-green}, \eqref{eq:radial-linear}, and \Cref{lem:projection} gives $4S_2=P$ for $\beta\ne0$.

\subsection{Completion of the proof}\label{subsec:identification}

The same estimates, applied without the determinant weight, give $\int_{X_2}d\Theta_Y=0$. Since $\psi_Y$ is the Gaussian density multiplied by $e^{2\pi Q}$, this gives $I(0,Y)=0$ for $\beta\ne0$. For the reduced linear data, the companion representative
\[
 A_0=\begin{pmatrix}0&1\\-\alpha&0\end{pmatrix},\qquad v=\binom{0}{1},\qquad w=(\tau,\beta)
\]
varies smoothly in the invariants, is regular for $\Delta\ne0$, and satisfies $\det[A_0v,v]=1$. Every regular self-adjoint $M$ with $\beta=0$ is a limit of regular self-adjoint matrices with $\beta\ne0$, by perturbing $u$. Their matching companion representatives converge to that of $M$. By the smoothness of $I(s,Y)$ established in \Cref{subsec:gaussian-derivative} and \Cref{cor:P-converges}, both $P=4S_2$ and the vanishing of $I(0,Y)$ extend to $\beta=0$. Consequently $S_2$ is smooth on the regular invariant locus corresponding to $W$.

This completes the proof of \Cref{thm:analytic} in all five invariant parameters.
\section{Normalization and passage to the group}\label{sec:normalization}
We continue to assume $n=2$.

In this section, we determine the normalization of the Gaussian function of Mihatsch, Sankaran and Yang. We then pass from the Lie algebra setting to the group setting and combine the results of \Cref{sec:geometry,sec:analytic} to obtain the desired comparison on each matching exponential chart.

\subsection{Normalization of the Gaussian function}
\begin{proposition}\label{prop:amplitude}
For the Haar measure of \Cref{subsec:gaussian-derivative}, the Thom-normalized Gaussian of \cite[Theorem~4.15]{MSY}, viewed on real matrices via $Y\mapsto iY$, is $2\Phi$. In particular, for regular semisimple $Y$ with $\det[A_0v,v]>0$,
\[
 I(0,Y)=\begin{cases}
 \tfrac12 e^{-2\pi Q},&\Delta<0,\ \beta>0,\\
 0,&\text{otherwise}.
 \end{cases}
\]
\end{proposition}
\begin{proof}
We compare the polynomials at the identity of the positive triangular subgroup. Write $\Phi_{\rm MQ}$ for the Gaussian of \cite[\S4.4]{MSY}. By their Theorem~4.7 and the definition of $\Phi_{\rm MQ}$, the Mathai--Quillen form for $iY$ on this subgroup is
\[
 e^{2\pi Q}\Phi_{\rm MQ}(h^{-1}Yh)\,d\log h_1\wedge d\log h_2\wedge dy,
\]
where the orientation is the one for which the transfer factor is positive on the symmetric representative with $A_0$ diagonal with decreasing entries and with positive entries of $v=w^\op$ (cf. their Example~4.17).

Write
\[
 Y^+=\frac{Y+Y^\op}{2}=\begin{pmatrix}a&b&p_1/2\\b&c&p_2/2\\p_1/2&p_2/2&d\end{pmatrix}.
\]
In the moving frame given by conjugation, the section of the negative bundle is the skew-symmetric part of $h^{-1}Yh$. The connection is orthogonal projection of the trivial connection. Thus its covariant derivative at the identity in a triangular tangent direction $H$ is the skew-symmetric part of $[Y^+,H]$: the contribution of the skew part of $Y$ cancels against the connection term. For the metric $-2Q$ on the negative subspace, the orthonormal skew basis is $(E_{12}-E_{21},E_{13}-E_{31},E_{23}-E_{32})/2$, under the identification by $i$. In this basis and the tangent basis $(E_{11},E_{22},E_{12})$ the covariant derivative has matrix
\[
 D_Y=\begin{pmatrix}-2b&2b&a-c\\-p_1&0&-p_2/2\\0&-p_2&-p_1/2\end{pmatrix}.
\]
Here the orientation of the combined bases is positive: on the symmetric representative just specified $\det D_Y>0$, in agreement with the oriented zero of the section. In particular,
\[
 \det D_Y=(a-c)p_1p_2-b(p_1^2-p_2^2)=\frac{\mathcal P_2(Y)}{\sqrt2}.
\]
The rank-three Mathai--Quillen formula of \cite[Definition~4.1]{MSY} gives the cubic coefficient
\[
 (2\pi)^{-3/2}(2\sqrt\pi)^3\det D_Y=2\mathcal P_2(Y).
\] The only other possible polynomial term is linear in $Y^+$. It transforms by $\det k$ under $k\in O(2)$, by the equivariance in \cite[Lemma~4.14]{MSY} and the same equivariance of the cubic term. But the $SO(2)$-invariant linear functionals on symmetric $3\times3$ matrices are spanned by the trace of the upper $2\times2$ block and the bottom diagonal entry, both invariant under reflections. Hence the linear term is zero.

Finally, the Gaussian factor is $e^{-2\pi\|Y\|_F^2}$, since the squared length of the section is $\|Y\|_F^2-Q$. This gives $\Phi_{\rm MQ}=2\Phi$. The asserted orbital integrals follow from \cite[Theorem~4.15]{MSY}, whose transfer factor is positive on the specified symmetric representative; conjugation transports the identity to every representative satisfying $\det[A_0v,v]>0$.
\end{proof}
\begin{remark}
The polynomial factor of the Gaussian given in \cite[Example~4.17]{MSY} is $\mathcal P_2$ in our notation. \Cref{prop:amplitude} suggests that, with the Haar measure specified in \cite[Example~4.17]{MSY}, the polynomial factor should be $2\mathcal P_2$ to agree with the Thom normalization of \cite[Theorem~4.15]{MSY}.
\end{remark}

\subsection{Passage to the group}
Put $\kappa_{\rm ph}=\eta'_\infty(i)$, so $\kappa_{\rm ph}^2=-1$. With $\mathscr D$ as in \Cref{prop:fc}(iii), the transfer factor on the symmetric space in our case is
\[
 \Omega_{\mathrm{tr}}(S)=\eta'_\infty\bigl(\det(S)^{-1}\mathscr D(S)\bigr),
\]
with the extension character fixed in \Cref{subsec:relative} (cf. \cite[(2.21), (2.23)]{Zhang}).
\begin{lemma}\label{lem:phase}
For every regular semisimple $Y\in\mathcal X_{\pi,L}$,
\[
 \Omega_{\mathrm{tr}}(-\xi e^{-iY})=\kappa_{\rm ph}\sgn\mathscr D(Y).
\]
\end{lemma}
\begin{proof}
By \Cref{prop:fc}(iii), for $Y$ of simple spectrum with eigenvalues $\lambda_1,\lambda_2,\lambda_3$, the determinant $\mathscr D$ changes under $f(z)=-e^{-iz}$ by a product of divided differences. Each factor is $i e^{-i(\lambda_a+\lambda_b)/2}\operatorname{sinc}((\lambda_b-\lambda_a)/2)$, where $\operatorname{sinc}z=\sin z/z$ at nonzero $z$ and $1$ at zero. Dividing by $\det(-e^{-iY})$ gives
\[
 \det(-e^{-iY})^{-1}\mathscr D(-e^{-iY})=i\mathscr D(Y)\prod_{a<b}\operatorname{sinc}((\lambda_a-\lambda_b)/2).
\]
The identity holds also at repeated eigenvalues by \Cref{prop:fc}(iii). Multiplication of $S$ by $\xi$ multiplies both the cyclic determinant and the determinant by $\xi^3$, so the ratio is unchanged. For three real roots in $(-\pi,\pi)$ all sinc factors are positive. For one real root and a conjugate pair the two mixed factors give a nonzero absolute square, and the remaining factor is $\sinh r/r>0$, with value one at zero. Thus the product is positive throughout the chart. Applying $\eta'_\infty$ proves the lemma.\end{proof}

To pass from the Gaussian orbital derivative to the relative orbital derivative on $\mathsf G'$, we first record the parameter-dependent orbital integral of a lift of a Schwartz function. Fix Haar measures on $\mathrm{GL}_2(\C)$ and $\mathrm{GL}_3(\R)$, using the Haar measure on $\mathrm{GL}_2(\R)$ fixed in \Cref{sec:analytic}.

On the linear side, suppose $\chi_L\in C_c^\infty(\mathrm{GL}_2(\C))$ has integral one, and $\widetilde f'\in\mathcal S(\mathrm{GL}_3(\C))$. For
\[
 f'(a_1,a_2)=\chi_L(a_1)\widetilde f'(\iota(a_1)^{-1}a_2),\qquad
 \bar f'(S)=\int_{\mathrm{GL}_3(\R)} \widetilde f'(a r')\,dr',\quad S=a\bar a^{-1},
\]
the second expression is independent of the choice of $a$. Set $\chi_{L,0}(s)=\int_{\mathrm{GL}_2(\C)}\chi_L(u^{-1})|\det u|_{\C}^s\,du$. \begin{lemma}\label{lem:linear-lift-reduction}
For a regular semisimple representative $(1,a)$, the integrals below converge absolutely for all $s\in\C$, and
\begin{equation}\label{eq:linear-reduction}
 O_{\Omega_{\mathrm{tr}}}(s,(1,a),f')
 =\Omega_{\mathrm{tr}}(S)\chi_{L,0}(s)\int_{\mathrm{GL}_2(\R)}\bar f'(\iota(r)^{-1}S\iota(r))\sgn\det r\,|\det r|_{\R}^{2s}\,dr.
\end{equation}
Here $\Omega_{\mathrm{tr}}(S)=\Omega_{\mathrm{tr}}((1,a))$; this is independent of the lift since the character is trivial on the second real factor. By left invariance of the transfer factor, it also equals $\Omega_{\mathrm{tr}}(\gamma)$ for any $\gamma=(a_1,a_2)$ whose reduced symmetric-space element is $S$. In particular, $\chi_{L,0}(0)=1$.
\end{lemma}
\begin{proof}
Write the right variables as $(r,r')$ and substitute $h_1=ru$ in the complex integral. Put $z=\iota(r)^{-1}ar'$. Then
\[
 z\bar z^{-1}=\iota(r)^{-1}S\iota(r).
\]
By the cyclicity and cocyclicity of $S$ (\Cref{subsec:relative}), the cyclic matrix argument of \Cref{subsec:gaussian-derivative} bounds $\|r\|+\|r^{-1}\|$ polynomially in $1+\|z\|+\|z^{-1}\|$. Since $r'=a^{-1}\iota(r)z$, the same holds for $\|r'\|+\|(r')^{-1}\|$. The test function becomes $\chi_L(u^{-1})\widetilde f'(z)$, and the weight splits into $|\det r|_{\R}^{2s}|\det u|_{\C}^s$. Since $u$ ranges over a compact set, Schwartz decay of $\widetilde f'$ absorbs the weight and its logarithmic derivatives and gives arbitrarily rapid decay in the group heights of $r$ and $r'$, locally uniformly in $s$. Together with polynomial volume growth of group-height balls, this gives absolute convergence and justifies differentiation under the integral. Integration in $r'$ gives $\bar f'$, and integration in $u$ gives $\chi_{L,0}(s)$. The value at $s=0$ follows from the normalization of $\chi_L$ and invariance of Haar measure under inversion.
\end{proof}

We now construct Schwartz lifts $\widetilde f'$ of Schwartz functions on the symmetric space.

Fix $\xi\in U(1)$ and $\vartheta\in C_c^\infty(\mathscr A_{\pi,\C})$. On $S_3\cap\mathcal Z_\xi$, put
\begin{equation}\label{eq:symtest}
 \bar f'_\vartheta(S)=2\kappa_{\rm ph}\vartheta(Y(S))e^{2\pi Q(Y(S))}\Phi(Y(S)),\qquad Y(S)=L_\xi(S),
\end{equation}
and extend by zero. The factor two is the reciprocal of the constant in \Cref{prop:amplitude}.
By \Cref{prop:fc}(iv) and Gaussian decay, $\bar f'_\vartheta$ is Schwartz: the spectral support is compact in the interior of the chart, $Q$ is bounded there, and the height and derivative bounds of the chart permit extension by zero. The map $\pi:\mathrm{GL}_3(\C)\to S_3$, $g\mapsto g\bar g^{-1}$, is a surjective Nash submersion with fibres the right cosets of $\mathrm{GL}_3(\R)$ (surjectivity follows by choosing a real basis of the fixed space of $z\mapsto S\bar z$). The differential $d\pi_1(A)=A-\bar A$ is surjective onto $T_1S_3=i\operatorname{Mat}_3(\R)$, so by equivariance $\pi$ is a submersion everywhere. By surjectivity of Schwartz pushforward \cite[Theorem~B.2.4]{AG}, using the chosen Nash Haar density on the fibres, there is $\widetilde f'_\vartheta\in\mathcal S(\mathrm{GL}_3(\C))$ such that
\[
 \int_{\mathrm{GL}_3(\R)}\widetilde f'_\vartheta(gr')\,dr'=\bar f'_\vartheta(\pi(g)).
\]
The function
\begin{equation}\label{eq:coupled}
 f'_\vartheta(g_1,g_2)=\chi_L(g_1)\widetilde f'_\vartheta(\iota(g_1)^{-1}g_2)
\end{equation}
is Schwartz (by the Nash change of variables on the product group), and \Cref{lem:linear-lift-reduction} shows that its relative orbital integrals vanish outside the invariant support of $\vartheta$.

\begin{proposition}\label{prop:grouplift}
Let $\vartheta$ be a smooth cutoff compactly supported in the space of invariants of a matching exponential chart. The test $f'_\vartheta$ in \eqref{eq:coupled} satisfies the following identities on the regular semisimple locus of that chart.
\begin{enumerate}
\item[(i)] The orbital integral $O_{\Omega_{\mathrm{tr}}}(0,\gamma,f'_\vartheta)$ is $\vartheta$ for $\Delta<0$, $\beta>0$, and zero on the other regular parameters.
\item[(ii)] On $\Delta>0$,
\[
 O'_{\Omega_{\mathrm{tr}}}(0,\gamma,f'_\vartheta)=4\vartheta S_2.
\]
\end{enumerate}
\end{proposition}
\begin{proof}
Choose a representative $(1,a)$ with $S=a\bar a^{-1}=-\xi e^{-iY}$ and $\det[A_0v,v]>0$. Then $\mathscr D(Y)=\Delta/\det[A_0v,v]$ by the Krylov determinant identity, so \Cref{lem:phase} gives $\Omega_{\mathrm{tr}}(S)=\kappa_{\rm ph}\sgn\Delta$. Apply \eqref{eq:linear-reduction} to the lift \eqref{eq:coupled}. Equivariance of the chart gives
\[
 O_{\Omega_{\mathrm{tr}}}(s,(1,a),f'_\vartheta)=2\kappa_{\rm ph}\Omega_{\mathrm{tr}}(S)\vartheta e^{2\pi Q} \chi_{L,0}(s) I(2s,Y).
\]
Here $\chi_{L,0}(0)=1$.

(i) For $\Delta<0$, $\beta>0$ \Cref{lem:phase} and \Cref{prop:amplitude} give $O_{\Omega_{\mathrm{tr}}}(0)=\vartheta$; on $\Delta>0$ and on $\Delta<0$, $\beta<0$ it vanishes by the preceding results.

(ii) On $\Delta>0$, $I(0,Y)=0$, so the term involving $\chi_{L,0}'(0)$ vanishes. Differentiation gives
\[
 O'_{\Omega_{\mathrm{tr}}}(0,\gamma,f'_\vartheta)=4\kappa_{\rm ph}\Omega_{\mathrm{tr}}(S)\vartheta e^{2\pi Q}I'(0,Y)=4\vartheta S_2=\vartheta P.
\]
There is no coordinate Jacobian because the equivariant exponential chart leaves the conjugating variable unchanged. This proves the assertion.\end{proof}

\subsection{Local comparison}
\begin{corollary}\label{cor:chartcomparison}
Fix $\xi\in U(1)$ and $\vartheta\in C_c^\infty(\mathscr A_{\pi,\C})$. For the Schwartz function $f'_\vartheta$ of \eqref{eq:coupled} in the chart $\xi$, there is a Schwartz function $f_\vartheta$ on $\mathsf G$ such that on matching regular semisimple orbits in the chart with the unitary orbit in $\mathsf G$,
\[
 \vartheta H(\delta)-O'_{\Omega_{\mathrm{tr}}}(0,\gamma,f'_\vartheta)=O_U(\delta,f_\vartheta).
\]
Both orbital integral terms vanish outside the image of $\operatorname{supp}\vartheta$ under $\widehat g_\xi$ (with the derivative on the form of signature $(1,1)$).
\end{corollary}
\begin{proof}
Let $f_0$ be as in \Cref{thm:geometric} for $G=G_\Delta$. On the unitary chart put $\bar f_\vartheta(-\xi e^{-iM})=f_0(M)$ and extend by zero. The compact invariant support keeps the matrix spectra in compact subsets of the strip and their images in compact subsets of the slit plane. \Cref{prop:fc}(iv), applied to the scalar exponential, its reciprocal and the inverse logarithm, gives
\[
 \|e^{-iM}\|+\|e^{iM}\|\le C(1+\|M\|)^2
\]
and polynomial bounds for derivatives of the logarithm in group height. The chain rule and the Schwartz estimates for $f_0$ give the Schwartz property of $\bar f_\vartheta$; compact support in the space of invariants of the chart permits extension by zero. Equivariance preserves the conjugation orbital integral without a Jacobian. Since scalar multiplication acts trivially on lines, the graph embeddings for $-\xi e^{-iM}$ and $e^{-iM}$ coincide, so $H(-\xi e^{-iM})=H(e^{-iM})$. Use the lift \eqref{eq:unitary-reduction} for $f_\vartheta$. The asserted identity follows from \Cref{thm:geometric}, \Cref{thm:analytic}, and \Cref{prop:grouplift}. The support assertion follows from the support of $f_0$ and the Schwartz function \eqref{eq:symtest}, using \eqref{eq:linear-reduction}.
\end{proof}

\section{Proof of the main theorem}\label{sec:patching}
We first prove \Cref{thm:main} for the Green current $G_\Delta$ constructed in \Cref{subsec:diaggreen} and then deduce the general case from \Cref{prop:green-independence}.

\begin{proof}[Proof of \Cref{thm:main}]
Let $K\subset\mathscr A_{\C}$ be the union of the closure of
\[
 \{\operatorname{inv}(g):g\in U(V)_{\mathrm{rs}},\ H(g)\ne0\}
\]
and the invariant image of the compact unitary form. Since $G_\Delta$ is supported on a set of bounded displacement, if $H(g)\ne0$, then there exists $h\in\mathsf H$ such that $h^{-1}gh$ moves $o$ by a bounded distance. Since $U(V)$ acts properly on its symmetric domain, the set of elements moving $o$ by a bounded distance is compact. Its image in the space of invariants is compact, and so is the invariant image of the compact unitary form. Hence $K$ is compact.

By \Cref{subsec:matrix}, we can choose finitely many exponential charts $\mathscr A_{\xi_i,\C}$ covering $K$. Choose functions
\[
 \chi_i\in C_c^\infty(\mathscr A_{\xi_i,\C}),
\]
extended by zero to $\mathscr A_{\C}$, such that $\sum_i\chi_i=1$ on a neighborhood of $K$. Put
\[
 \vartheta_i=\chi_i\circ\widehat g_{\xi_i}.
\]
Let $f'_i$ and $f_i$ be the Schwartz functions associated with $\vartheta_i$ in \Cref{prop:grouplift} and \Cref{cor:chartcomparison}, respectively. Put
\begin{equation}\label{eq:patch}
 f'^0=\sum_i f'_i,\qquad f_{\mathrm{corr}}=\sum_i f_i.
\end{equation}
By \Cref{prop:grouplift}(i), $f'^0$ transfers to the constant function $1$ on the compact unitary form and to zero on all other unitary forms. By \Cref{cor:chartcomparison} and its support assertion, for matching regular semisimple elements $\gamma$ and $\delta$ with $\delta\in\mathsf G$, we have
\[
 \begin{aligned}
 O_U(\delta,f_{\mathrm{corr}})
 &=\Bigl(\sum_i\chi_i(\operatorname{inv}(\delta))\Bigr)H(\delta)-O'_{\Omega_{\mathrm{tr}}}(0,\gamma,f'^0)\\
 &=H(\delta)-O'_{\Omega_{\mathrm{tr}}}(0,\gamma,f'^0).
 \end{aligned}
\]
This proves the theorem for $G_\Delta$.

For an arbitrary $G$ as in the theorem, by \Cref{prop:green-independence} and \eqref{eq:unitary-reduction}, there exists a Schwartz function $f_G$ on $\mathsf G$ such that
\[
 H(\delta,G)-H(\delta)=O_U(\delta,f_G).
\]
Replacing $f_{\mathrm{corr}}$ by $f_{\mathrm{corr}}+f_G$, we obtain the desired identity.
\end{proof}

\end{document}